\documentclass[11pt,a4paper]{amsart}
\usepackage{amsmath,amssymb,amsthm}
\usepackage[margin=1in]{geometry}
\usepackage{enumitem}
\usepackage[hidelinks]{hyperref}
\makeatletter
\@namedef{subjclassname@2020}{\textup{2020} Mathematics Subject Classification}
\makeatother
\newtheorem{theorem}{Theorem}[section]
\newtheorem{proposition}[theorem]{Proposition}
\newtheorem{lemma}[theorem]{Lemma}
\newtheorem{corollary}[theorem]{Corollary}
\newtheorem{question}[theorem]{Question}
\newtheorem*{thmA}{Theorem A}
\newtheorem*{corB}{Corollary B}
\newtheorem*{corC}{Corollary C}
\newtheorem*{thmD}{Theorem D}
\newtheorem*{thmE}{Theorem E}
\newtheorem*{thmF}{Theorem F}
\newtheorem*{thmG}{Theorem G}
\newtheorem*{thmH}{Theorem H}
\newtheorem*{thmI}{Theorem I}
\newtheorem*{conjGL}{Galois--Lehmer Conjecture}
\theoremstyle{definition}

\newtheorem{example}[theorem]{Example}
\theoremstyle{remark}
\newtheorem{remark}[theorem]{Remark}
\numberwithin{equation}{section}

\newcommand{\Q}{\mathbb{Q}}
\newcommand{\Z}{\mathbb{Z}}
\newcommand{\C}{\mathbb{C}}
\newcommand{\R}{\mathbb{R}}
\newcommand{\F}{\mathbb{F}}
\newcommand{\Qbar}{\overline{\mathbb{Q}}}
\newcommand{\OO}{\mathcal{O}}
\newcommand{\cF}{\mathcal{F}}
\newcommand{\fD}{\mathfrak{D}}
\newcommand{\fd}{\mathfrak{d}}
\newcommand{\disc}{\operatorname{disc}}
\newcommand{\Ann}{\operatorname{Ann}}
\newcommand{\Gal}{\operatorname{Gal}}
\newcommand{\Alt}{\operatorname{Alt}}
\newcommand{\Sym}{\operatorname{Sym}}
\newcommand{\Stab}{\operatorname{Stab}}
\newcommand{\ord}{\operatorname{ord}}

\begin{document}

\title{Heights in algebraic extensions of bounded root discriminant}
\author[Piyush Kumar Jha and R. Thangadurai]{Piyush Kumar Jha and  R. Thangadurai $^{1,2}$}
 \address[Piyush Kumar Jha]{3rd year, B.Sc (Mathematics), Chennai Mathematical Institute, H1, SIPCOT IT Park, Siruseri, Kelambakkam 603103, India}
 \address[R. Thangadurai]{${}^{1}$ Harish-Chandra Research Institute, Chhatnag Road, Jhunsi, Prayagraj 211019, India.}
\address[R. Thangadurai]{${}^{2}$ Homi Bhabha National Institute, Training School Complex, Anushaktinagar, Mumbai, 400094 India.}
 
\email[Piyush Kumar Jha]{piyushj.ug2024@cmi.ac.in}
\email[R.Thangadurai]{thanga@hri.res.in}

\begin{abstract}
For a number field $K$ let $D_K=\log|\disc K|/[K:\Q]$ be its logarithmic root discriminant, and say that an algebraic extension $\cF/\Q$ has bounded root discriminant if $D_K$ is bounded on its finite subfields. Using the absolute spectral height theorem of OpenAI as the only external input, we prove that such an extension satisfies a relative Bogomolov property: for every $R\ge1$ there is an explicit $c(\cF,R)>0$ with $h(x)\ge c(\cF,R)$ for all $x\in\Qbar^\times$ of infinite order with $[\cF(x):\cF]\le R$. No condition is imposed on the ramification of $\cF(x)/\cF$. Consequently $\log M(x)\ge c(\cF,R)\deg x$ on this class, a form of Lehmer's conjecture much stronger than the conjecture itself. In particular the maximal extension $K_S^t$ of $\Q$ unramified outside a finite set $S$ of primes and tamely ramified at $S$ satisfies $h(x)>0.107894/\prod_{p\in S}p$, which answers a question of Ellenberg. The new unconditional ingredient is a discriminant--height inequality bounding the relative root discriminant of $K(y)/K$ by the height of $y$, proved with a homogeneous Vandermonde determinant and the product formula.

We then study normal closures and composita. Bounded root discriminant and the Bogomolov property do not survive normal closure: we construct an extension of arbitrarily small root discriminant excess whose normal closure contains $3^{1/3^j}$ for all $j$ and units of arbitrarily small height. On the positive side, for the compositum $\mathcal H$ of the normal closures of a family of number fields whose truncated differents are uniformly small, we prove the near-linear bound $\log M(x)\ge (n/r)\exp(-(\log n)^{6/7}(\log\log n)^{2/3})$, where $n$ is the least degree of a power of $x$ and $r=[\mathcal H(x):\mathcal H]$, and a uniform height gap for Galois generators. We formulate a Galois--Lehmer conjecture predicting the linear bound $\log M(x)\gg n$ in bounded relative degree over $\mathcal H$, and prove two cases of this philosophy: the relative Bogomolov property over composita with virtually nilpotent finitely ramified extensions, and the Bogomolov property for the compositum of the radical-free subextensions of $\mathcal H$ whose minimal normal subgroups have a bounded number of nonalternating simple factors.
\end{abstract}

\maketitle

\section{Introduction}\label{sec:intro}

\subsection{Heights and the Bogomolov property}
Let $h$ denote the absolute logarithmic Weil height on $\Qbar$. By Kronecker's theorem \cite{Kro}, $h(x)=0$ exactly when $x=0$ or $x$ is a root of unity. A set $\mathcal X\subseteq\Qbar$ has the \emph{Bogomolov property} if there is $c>0$ with $h(x)\ge c$ for every $x\in\mathcal X$ of infinite multiplicative order. Every number field has this property by Northcott's theorem \cite{Nor}: there are only finitely many algebraic numbers of bounded degree and bounded height. So the question concerns infinite extensions of $\Q$. The Bogomolov property is known for the field of totally real numbers (Schinzel \cite{Sch}), for the maximal abelian extension $\Q^{\mathrm{ab}}$ (Amoroso and Dvornicich \cite{AD}), for fields of bounded local degree at some prime (Bombieri and Zannier \cite{BZ}), for $\Q(E_{\mathrm{tors}})$ with $E/\Q$ an elliptic curve (Habegger \cite{Hab}), and for fields cut out by Galois representations with big local image (Conti and Terracini \cite{CT}). In each case a structural constraint keeps the conjugates of an element from clustering near the unit circle in every completion.

For $x\in\Qbar^\times$ write $d(x)=[\Q(x):\Q]$ and $m(x)=\log M(x)=d(x)h(x)$ for the logarithmic Mahler measure of its minimal polynomial. Lehmer's problem \cite{Leh} asks for an absolute $c>0$ with $m(x)\ge c$ for all $x$ of infinite order. By Smyth's theorem \cite{Smyth}, it concerns reciprocal polynomials. A lower bound for the height on a set implies $m(x)\ge c\,d(x)$ there, which is much stronger than Lehmer's bound.

\subsection{Ellenberg's question}
Let $S$ be a finite set of primes, $K_S^t$ the maximal extension of $\Q$ unramified outside $S$ and tamely ramified at the primes of $S$, and $G_S^t=\Gal(K_S^t/\Q)$. By class field theory every open subgroup of $G_S^t$ has finite abelianization, which makes $G_S^t$ a natural candidate for spectral expansion. In his survey on superstrong approximation \cite{Ell}, Ellenberg suggests, by analogy with the function field case, that expansion of Galois groups should force the Bogomolov property, and asks:

\begin{question}[Ellenberg {\cite[Question~15]{Ell}}]\label{q:ell}
Does $K_S^t$ have the Bogomolov property?
\end{question}

The field $K_S^t$ has bounded ramification but unbounded local degrees, so the theorem of Bombieri and Zannier does not apply. It does have \emph{bounded root discriminant}: for nonempty $S$ every finite subfield $K$ satisfies $D_K<\sum_{p\in S}\log p$ (Lemma~\ref{lem:tame}). We show that bounded root discriminant alone suffices for the Bogomolov property, and for a relative version of it.

\subsection{Notation}
For a number field $K$ put $D_K=\log|\disc K|/[K:\Q]$. For an algebraic extension $\cF/\Q$ put
\[
D^*(\cF)=\sup\{D_K:\ K\subseteq\cF,\ [K:\Q]<\infty\}.
\]
We say that $\cF$ has \emph{bounded root discriminant} if $D^*(\cF)<\infty$. Examples are the union of an infinite unramified tower over a number field $K$, for which $D^*=D_K$; the fields $K_S^t$; and their subfields. We do not assume that $\cF/\Q$ is Galois. For a finite place $v$ of a number field $K$ let $S_v(K)$ be the normalized valuation of the local different (Section~\ref{sec:disc}), and for an integer $k\ge1$ put
\[
E_K(k)=\sum_{v\ \mathrm{finite}}n_v\big(S_v(K)-\nu_v(k)\big)_+ ,
\]
the part of $D_K$ \emph{not absorbed} by $k$; here $n_v$ are the local degree weights and $\nu_v(p)=\log p$. In the language of Chen \cite{OAI2} this is the truncated different $R_K(k)$. For $x\in\Qbar^\times$ of infinite order put
\[
n(x)=\min_{j\ge1}d(x^j),
\]
the least degree of a power of $x$; $x$ is \emph{power-stable} if $n(x)=d(x)$.

\emph{Conventions on fields.} All fields lie in a fixed algebraic closure $\Qbar$ of $\Q$. Roman capitals $K$, $L$, $F$, $M$, possibly with indices or primes ($K_0$, $K_i$, $L'$, \dots), always denote number fields, that is, finite extensions of $\Q$; as a rule $K$ is a base or input field and $L$ an extension of it. For a place $v$ of $K$ and a place $w$ of $L$ above it, $K_v$ and $L_w$ are the completions, $\nu_v$ and $\nu_w$ the normalized valuations introduced in Section~\ref{sec:disc}, and $K_v^0$ the maximal unramified subextension of $K_v/\Q_p$; a finite extension of $\Q_p$ considered on its own is also written $K_v$. Calligraphic capitals denote algebraic extensions of $\Q$ that are in general of infinite degree: $\cF$ an extension of bounded root discriminant, $\mathcal B$ a Galois extension of bounded root discriminant, $\mathcal H$ the compositum of normal closures of Theorem~F, $\mathcal T$ a virtually nilpotent finitely ramified tower, $\mathcal L$ a compositum of $\mathcal B$ with $p$-adic Lie extensions, and $\mathcal C$ the extension of Theorem~E (built from the pro-$3$ extensions $\mathcal A\subseteq\mathcal M$ in Section~\ref{sec:counter}). Galois groups and other groups are denoted by roman or Greek letters ($G$, $P$, $Q$, $\Gamma$, $\Pi$, \dots), and Fraktur letters $\mathfrak A$, $\mathfrak B$ are used in Section~\ref{sec:lie} for an absolute Galois group and a set of blocks.

\subsection{The analytic input}
The only external input is the absolute spectral height theorem of OpenAI \cite{OAI}. In Section~\ref{sec:OAI} we specialize it, for a suitable frequency profile, to the following inequality, in which $J(\alpha)\ge0$ is a differential invariant measuring the part of the local differents seen by $\alpha$ (Section~\ref{sec:j}).

\begin{theorem}\label{thm:OAI}
Assume \cite[Theorem~2.1]{OAI}. For every algebraic number $\alpha\notin\Q$,
\[
2h(\alpha)+J(\alpha)\ >\ \kappa:=0.215788318572119 .
\]
Consequently, for every number field $K$, every $x\in K^\times$ of infinite order and every integer $k\ge1$,
\[
2k\,h(x)+E_K(k)\ >\ \kappa .
\]
\end{theorem}

The simplest admissible profile gives the constant $\eta=\gamma+\log2\pi-5\log2+3\log\frac32=0.16575\ldots$; the profile of Section~\ref{sec:OAI} improves this by about $30.19\%$. All results below that involve $\kappa$ are conditional on \cite[Theorem~2.1]{OAI}; everything else is unconditional.

\subsection{Fields of bounded root discriminant}

\begin{thmA}
Assume \cite[Theorem~2.1]{OAI}. Let $\cF/\Q$ have bounded root discriminant. Choose a finite subfield $K_0\subseteq\cF$ with $D^*(\cF)-D_{K_0}<\kappa/3$ and put
\[
N_0=\prod_{p\mid\disc K_0}p^{\lceil\max_{v\mid p}S_v(K_0)/\log p\rceil}.
\]
For $R\ge1$ let $W_R\ge2$ be the least integer with $(R-1)\frac{\log W_R}{W_R-1}\le\frac\kappa3$. Then
\[
h(x)\ \ge\ c(\cF,R):=\frac{\kappa}{6R\max(N_0,W_R-1)}
\]
for every $x\in\Qbar^\times$ of infinite order with $[\cF(x):\cF]\le R$.
\end{thmA}

\begin{corB}[Bogomolov property]
Under the hypotheses of Theorem~A, $h(x)>\kappa/(3N_0)$ for every $x\in\cF^\times$ of infinite order.
\end{corB}

\begin{corC}[Ellenberg's question]
Assume \cite[Theorem~2.1]{OAI}. Let $S$ be a finite set of primes and $N_S=\prod_{p\in S}p$. Then
\[
h(x)\ >\ \frac{\kappa}{2N_S}\ >\ \frac{0.107894}{N_S}\qquad(x\in K_S^t\ \text{of infinite order}).
\]
\end{corC}

The new unconditional ingredient that allows arbitrary relative ramification in Theorem~A is the following.

\begin{thmD}[Discriminant--height inequality]
Let $K$ be a number field, $y\ne0$ algebraic, $L=K(y)$, $b=[L:K]$ and $T\ge2$, and suppose that $K(y^j)=L$ for $1\le j<T$. Then
\[
D_L-D_K\ \le\ (b-1)\Big(\frac{\log T}{T-1}+2(T-1)h(y)\Big).
\]
\end{thmD}

\subsection{Normal closures}
Theorem~A concerns elements of bounded relative degree over $\cF$. One cannot simply pass to the normal closure of $\cF$.

\begin{thmE}[Normal closures can destroy both properties]
There is a squarefree integer $N_*$ such that for every $\tau>0$ there is an algebraic extension $\mathcal C/\Q$, unramified outside the primes dividing $N_*$, with
\[
\sup_{K}E_K(N_*)\le\tau,\qquad\sup_KD_K\le\log N_*+\tau
\]
over the finite subfields $K\subseteq \mathcal C$, whose normal closure contains $3^{1/3^j}$ for every $j\ge1$ and algebraic units of arbitrarily small positive height.
\end{thmE}

The radicals in Theorem~E have $n(x)=1$. For power-stable elements the situation is better. Fix an integer $N\ge1$ and $0\le\varepsilon<\kappa/3$, and let $\mathcal H$ be the compositum of the normal closures over $\Q$ of any family of number fields $K$ with $E_K(N)\le\varepsilon$. Put $\mathcal E(n)=(\log n)^{6/7}(\log\log n)^{2/3}$.

\begin{thmF}[Near-linear bound in normal closures]
Assume \cite[Theorem~2.1]{OAI}. For $x\in\Qbar^\times$ of infinite order put $n=n(x)$ and $r=[\mathcal H(x):\mathcal H]$. If $n$ is sufficiently large in terms of $N$ and $\varepsilon$ only, then
\[
\log M(x)\ \ge\ \frac nr\exp\big(-\mathcal E(n)\big).
\]
In particular $r\,\log M(x)\ge c(N,\varepsilon,\delta)\,n^{1-\delta}$ for every $\delta>0$ and all $x$.
\end{thmF}

For Galois generators we obtain a uniform gap.

\begin{thmG}[Galois generators]
Assume \cite[Theorem~2.1]{OAI}. Let $\Q(x)/\Q$ be Galois, and suppose that $E_K(N)\le\varepsilon<\kappa/3$ and $[K(x^j):K]\le R$ for some number field $K$ and integers $N,j,R\ge1$. Then
\[
h(x)\ \ge\ \min\Big\{\frac{\log5}{960},\ \frac{\kappa-3\varepsilon}{16R^3\max(N^2,W-1)}\Big\},\qquad W=1+\Big\lceil\Big(\frac{2R^3}{\kappa-3\varepsilon}\Big)^2\Big\rceil .
\]
\end{thmG}

\subsection{The Galois--Lehmer conjecture, nilpotent towers and simple factors}
Theorem~E shows that no height gap holds in general normal closures, and Theorem~F gives the exponent $1-o(1)$. For power-stable elements of bounded relative degree we expect the linear bound to hold in general.

\begin{conjGL}
Let $N$, $\varepsilon$ and $\mathcal H$ be as in Theorem~F. For every $R\ge1$ there is $c(N,\varepsilon,R)>0$ such that
\[
\log M(x)\ \ge\ c(N,\varepsilon,R)\,n(x)
\]
for every $x\in\Qbar^\times$ of infinite order with $[\mathcal H(x):\mathcal H]\le R$.
\end{conjGL}

% ---- Insert in Section 1.7, immediately after \end{conjGL} ----

The Galois--Lehmer conjecture lies between two classical problems. Lehmer's problem \cite{Leh} asks for an absolute constant $c>0$ with $\log M(\alpha)\ge c$ for every algebraic number $\alpha$ which is not zero and not a root of unity; equivalently, $h(\alpha)\ge c/[\Q(\alpha):\Q]$. It is known for non-reciprocal $\alpha$ by Smyth \cite{Smyth}, and in general up to a factor $(\log\log d/\log d)^3$ by Dobrowolski \cite{Dob}. The Bogomolov property asks for more, namely a lower bound for $h$ which does not depend on the degree, and so it can hold only for special infinite extensions of $\Q$. Schinzel \cite{Sch} proved it for the field of totally real numbers. Amoroso and Dvornicich \cite{AD} proved it for the maximal abelian extension $\Q^{\mathrm{ab}}$, with the explicit bound $h(\alpha)\ge\frac{\log5}{12}$ for every $\alpha\in\Q^{\mathrm{ab}}$ which is not zero and not a root of unity. Bombieri and Zannier \cite{BZ} introduced the term \emph{property~(B)} and proved it for every Galois extension of $\Q$ whose local degrees are bounded at some prime, in particular for the field of totally $p$-adic numbers; Amoroso, David and Zannier \cite{ADZ} studied which fields have property~(B) in general. Habegger \cite{Hab} established property~(B) for the field generated by the torsion points of an elliptic curve over $\Q$, the first non-abelian example of this kind, and Conti and Terracini \cite{CT} extended this to fields cut out by Galois representations with big local image.

Between these two extremes are relative versions of Lehmer's problem, in which $\Q$ is replaced by an infinite base field and the bound is required to be linear in the relative degree. Amoroso and Zannier \cite{AZ} proved such a relative Dobrowolski bound over $\Q^{\mathrm{ab}}$: for $\alpha$ of degree $D$ over $\Q^{\mathrm{ab}}$, not zero and not a root of unity, $h(\alpha)$ is at least a constant times $D^{-1}$, up to a power of $\log\log 5D/\log 2D$. When $\Q(\alpha)/\Q$ is itself Galois, Amoroso and David \cite{ADa} proved Lehmer's inequality $\log M(\alpha)\ge c$ without any logarithmic loss; this is the Galois case referred to in the name of the conjecture. The Galois--Lehmer conjecture is the corresponding statement over the composita of normal closures $\mathcal H$ of Theorem~F: the base field is a field of the kind considered in Section~1.6, the hypothesis $[\mathcal H(x):\mathcal H]\le R$ plays the role of a bounded relative degree, and the conclusion $\log M(x)\ge c\,n(x)$ is linear in the number $n(x)$ of distinct conjugates up to torsion, as in Lehmer's problem. Theorem~E shows that the exponent $1$ cannot be replaced by a degree-free bound for the height in these fields, and Theorem~F proves the conjecture up to the factor $n(x)^{-\varepsilon(n(x))}$. A different, $p$-adic, route to Lehmer-type bounds, through the number of conjugates of $\alpha$ lying in a fixed finite extension of $\Q_p$, was recently found by Dixit and Kala \cite{DK} and see also S. Checcoli and A. Fehm \cite{SC}.

% ---- New bibliography entries (add to the existing list in alphabetical order) ----

By the norm descent (Lemma~\ref{lem:normdescent}) the conjecture is equivalent to a uniform height gap for power-stable elements of bounded relative degree over $\mathcal H$. In Section~\ref{subsec:remaining} we reduce it to a dichotomy for the ramification of the coefficient fields of blocks of conjugates: either the truncated different is annihilated by a fixed integer, or some inertia element has a large ramification break relative to the size of its conjugacy class. The following two theorems establish this dichotomy in two situations.

Ramification in finitely ramified $p$-adic Lie extensions is controlled by Sen's theorem, and deep inertia elements there have small conjugacy classes. We call an extension \emph{finitely ramified} if only finitely many rational primes ramify in it.

\begin{thmH}[Virtually nilpotent towers]
Assume \cite[Theorem~2.1]{OAI}. Let $\mathcal B/\Q$ be Galois of bounded root discriminant, and let $\mathcal T/\Q$ be a finitely ramified Galois extension whose group has an open nilpotent subgroup of finite class. For every $R$ there is $c_*(\mathcal B,\mathcal T,R)>0$ with $h(x)\ge c_*$ whenever $[\mathcal B\mathcal T(x):\mathcal B\mathcal T]\le R$. This applies to the compositum of all class-$\le c$ Galois subextensions of the maximal pro-$p$ extension of a number field unramified outside a finite set.
\end{thmH}

\begin{thmI}[Simple factors]
Assume \cite[Theorem~2.1]{OAI}. Let $\mathcal H$ be as in Theorem~F and $b_0\ge1$. Let $\mathcal H_{b_0}$ be the compositum of the finite Galois subextensions $K/\Q$ of $\mathcal H$ whose group is radical-free and whose minimal normal subgroups are products of at most $b_0$ nonalternating nonabelian simple groups. There is an explicit $M=M(N,\varepsilon,b_0)$ with $E_K(M)=0$ for all finite $K\subseteq \mathcal H_{b_0}$. Hence $\mathcal H_{b_0}$ has the Bogomolov property, uniformly in the family, and in every bounded relative degree. For $b_0=1$ one may take $M\mid N^5$, so that $h(x)>0.107894/N^5$ on $\mathcal H_1$.
\end{thmI}

\subsection{Strategy}
\begin{enumerate}[label=\arabic*.,leftmargin=*]
\item \emph{Local invariant.} For $t$ integral in a $p$-adic field, $j(t)$ is the valuation of the annihilator of $dt$ among Kähler differentials, a cyclic module isomorphic to $\OO/\fD$. Passing from $x$ to $x^k$ multiplies $dx$ by $kx^{k-1}$, which kills the part of the different absorbed by $k$: $J(x^k)\le E_K(k)$.
\item \emph{Analytic input.} The spectral height theorem bounds $2h+J$ from below (Theorem~\ref{thm:OAI}).
\item \emph{Towers and heights.} $E_L(k)\le E_K(k)+D_L-D_K$, and Theorem~D bounds $D_L-D_K$ by the height. A norm descent replaces $x$ by a power-stable element without increasing degree times height.
\item \emph{Normal closures.} Following Chen \cite{OAI2}, ramification in a normal closure is compared with ramification in one input field by comparing the fractions of points moved by inertia elements in two permutation actions. Small height forces, via the product theorem of Amoroso and Viada, large alternating groups on blocks of conjugates; we then construct short products of conjugates of small height over a field to which the truncated different transfers directly, and apply the relative bound.
\item \emph{Ramification congruences.} A nontrivial inertia element $\sigma$ with large break forces congruences between a block of conjugates and its image under $\sigma$, which a projective proximity version of Theorem~D converts into a height bound whenever the conjugacy class of $\sigma$ is small. In the $p$-adic Lie extensions arising from virtually nilpotent towers this is guaranteed by Sen's filtration theorem and the structure of uniform pro-$p$ groups.
\end{enumerate}

\subsection{Relation to the work of Chen}\label{subsec:chen}
While this work was being completed, Chen with OpenAI Codex \cite{OAI2} independently answered Ellenberg's question from the same spectral input. In \cite[Proposition~2.1]{OAI2} the spectral inequality is converted into $2Nh(x)+R_K(N)>\kappa_C$ with $\kappa_C=0.8588-\log2$; this is the second inequality of Theorem~\ref{thm:OAI} with a smaller constant, and $R_K=E_K$. Their truncated spectral derivative corresponds to our invariant $j$ through \eqref{eq:spectral}. Their Theorem~1.3 coincides with Corollaries~B and~C up to the constant. The two works differ as follows.
\begin{enumerate}[label=(\arabic*),leftmargin=*]
\item Theorem~A allows arbitrary ramification of $\cF(x)/\cF$, controlled by the unconditional Theorem~D; the relative theorem \cite[Theorem~3.1]{OAI2} restricts the ramification of $\cF(x)/\cF$ in advance and controls it by counting orbits of wild inertia groups, with better dependence on the relative degree.
\item For normal closures, \cite[Theorem~4.1]{OAI2} proves a Lehmer bound $\log M(x)\ge c$; Theorem~F improves this to the near-linear bound $\log M(x)\ge (n/r)e^{-\mathcal E(n)}$, and Theorems~G, H and I give height gaps in further classes. Theorem~E shows that a height gap cannot hold in general normal closures. We use Chen's norm descent, his comparison of moved fractions, his selection argument and his conjugacy class estimate, and indicate this at each place.
\item The constant $\kappa$ improves both $\eta$ and $\kappa_C$, through a better frequency profile with a contact correction.
\end{enumerate}

\subsection*{Organization}
Section~\ref{sec:disc} recalls local discriminant exponents. Section~\ref{sec:j} introduces the differential invariant. Section~\ref{sec:OAI} derives Theorem~\ref{thm:OAI}. Section~\ref{sec:disch} proves Theorem~D and a projective proximity variant. Section~\ref{sec:stable} contains the norm descent. Section~\ref{sec:key} proves the key estimate, Theorem~A and Corollaries~B and~C. Section~\ref{sec:perm} collects ramification comparisons between permutation actions. Section~\ref{sec:normal} proves Theorem~F, Section~\ref{sec:counter} Theorem~E, and Section~\ref{sec:galois} Theorem~G. Section~\ref{sec:lie} proves Theorem~H, and Section~\ref{sec:simple} Theorem~I. Section~\ref{sec:remarks} discusses the Galois hypothesis, the remaining problem behind the Galois--Lehmer Conjecture, Lie extensions, and the status of the results. Theorem~D is proved as Theorem~\ref{thm:DLF}, Theorem~F as Theorem~\ref{thm:normal}, and Theorem~I in the sharper form of Theorem~\ref{thm:simple}.

\section{Local discriminant exponents}\label{sec:disc}

\subsection{Normalizations}
Let $K$ be a number field. For a place $v$ of $K$ above the place $p\le\infty$ of $\Q$ put
\[
n_v=\frac{[K_v:\Q_p]}{[K:\Q]},\qquad\text{so that}\qquad\sum_{v\mid p}n_v=1 .
\]
The absolute values $|\cdot|_v$ extend the standard ones of $\Q_p$ and $\R$, and the product formula reads
\[
\sum_vn_v\log|a|_v=0\qquad(a\in K^\times).
\]
The height is $h(a)=\sum_vn_v\log^+|a|_v$, where $\log^+u=\max(0,\log u)$. For a finite place $v\mid p$ with prime ideal $\mathfrak p_v$, ramification index $e_v$ and residue degree $f_v$, we use the valuation
\[
\nu_v(a)=\frac{\operatorname{ord}_{\mathfrak p_v}(a)}{e_v}\log p=-\log|a|_v,
\]
normalized by $\nu_v(p)=\log p$. Then $n_v=e_vf_v/[K:\Q]$. Factorizing the ideal $(a)$ and using $N\mathfrak p_v=p^{f_v}$ gives
\[
\sum_{v\ \mathrm{finite}}n_v\nu_v(a)=\sum_v\frac{f_v\operatorname{ord}_{\mathfrak p_v}(a)\log p}{[K:\Q]}=\frac{\log|N_{K/\Q}(a)|}{[K:\Q]}\qquad(a\in\OO_K\setminus\{0\}).
\]
The same normalization is used for fractional ideals.

If $L/K$ is finite and $w\mid v$, then $\nu_w$ restricts to $\nu_v$ on $K$, and
\[
n_w=\frac{[L_w:\Q_p]}{[L:\Q]}=\frac{[L_w:K_v]\,[K_v:\Q_p]}{[L:K]\,[K:\Q]}=\frac{[L_w:K_v]}{[L:K]}\,n_v .
\]
Since $\sum_{w\mid v}[L_w:K_v]=[L:K]$, this gives $\sum_{w\mid v}n_w=n_v$. We use both facts repeatedly.

\subsection{The local discriminant exponent}
For a finite extension $K_v/\Q_p$ let $\fD_{K_v/\Q_p}$ be its different. This is the inverse of the trace dual $\{a\in K_v:\operatorname{Tr}_{K_v/\Q_p}(a\OO_{K_v})\subseteq\Z_p\}$ of $\OO_{K_v}$; see \cite[Chapter~III]{Serre}. Define
\[
S_v(K)=\nu_v(\fD_{K_v/\Q_p})\ge0 .
\]

\begin{lemma}\label{lem:DF}
$D_K=\sum_{v\ \mathrm{finite}}n_vS_v(K)$.
\end{lemma}

\begin{proof}
The discriminant ideal of $K$ is the norm of the different of $K/\Q$, which is the product of the local differents \cite[Chapter~III, \S\S3--4]{Serre}; a local different $\mathfrak p_v^{a_v}$ contributes $f_va_v\log p/[K:\Q]=n_vS_v(K)$ to $D_K$.
\end{proof}

\begin{lemma}[Towers]\label{lem:tower}
Let $L/K$ be a finite extension of degree $b$, with relative discriminant ideal $\fd_{L/K}$. For finite places $w\mid v$ of $L$ and $K$ put $S_w(L/K)=\nu_w(\fD_{L_w/K_v})$. Then
\[
S_w(L)=S_v(K)+S_w(L/K),\qquad D_L=D_K+D_{L/K},
\]
where
\[
D_{L/K}:=\sum_{w\ \mathrm{finite}}n_wS_w(L/K)=\frac{\log N_{K/\Q}\fd_{L/K}}{[L:\Q]}=\frac1b\sum_{v\ \mathrm{finite}}n_v\nu_v(\fd_{L/K})\ \ge0 .
\]
In particular $D_L\ge D_K$, with equality if $L/K$ is unramified at all finite places.
\end{lemma}

\begin{proof}
The first formula is the transitivity of the different, $\fD_{L_w/\Q_p}=\fD_{L_w/K_v}\fD_{K_v/\Q_p}\OO_{L_w}$ \cite[Chapter~III, \S4, Proposition~8]{Serre}. Multiplying by $n_w$, summing, and using $\sum_{w\mid v}n_w=n_v$ and Lemma~\ref{lem:DF} gives $D_L=D_K+D_{L/K}$. The other expressions follow from $\disc L=(\disc K)^b\,N_{K/\Q}\fd_{L/K}$ \cite[Chapter~III, \S4]{Serre} and the norm formula above.
\end{proof}

\begin{lemma}\label{lem:tame}
Let $K_v/\Q_p$ be finite with ramification index $e$, and write $\nu_v$ for its normalized valuation, with $\nu_v(p)=\log p$.
\begin{enumerate}[label=(\alph*)]
\item If $p\nmid e$ (tame ramification), then $\nu_v(\fD_{K_v/\Q_p})=(1-\frac1e)\log p<\log p$. It is $0$ if $e=1$.
\item In general $\nu_v(\fD_{K_v/\Q_p})\le(1-\frac1e+\operatorname{ord}_p(e))\log p$.
\end{enumerate}
Consequently, for nonempty $S$, every finite subfield $K$ of $K_S^t$ satisfies $S_v(K)<\log p$ for $v\mid p\in S$, $S_v(K)=0$ for $v\nmid N_S$, and $D_K<\sum_{p\in S}\log p$.
\end{lemma}

\begin{proof}
Parts (a) and (b) are \cite[Chapter~III, \S6, Proposition~13 and Remark~1]{Serre}. For the final statement, let $K\subseteq K_S^t$ be finite and $v\mid p$ a finite place of $K$. If $p\notin S$, then $S_v(K)=0$; if $p\in S$, then $S_v(K)<\log p$ by (a). By Lemma~\ref{lem:DF} and $\sum_{v\mid p}n_v=1$, $D_K<\sum_{p\in S}\log p$.
\end{proof}

\begin{example}
For $K=\Q(\sqrt5)$ the prime $5$ is tamely ramified with $e=2$, so $S_v(K)=\frac12\log5$ and $D_K=\frac12\log5$, in agreement with $\disc K=5$.
\end{example}

\section{The differential invariant}\label{sec:j}

\subsection{Definition}
Let $K_v/\Q_p$ be finite, let $K_v^0$ be its maximal unramified subextension, $\pi$ a uniformizer of $K_v$ and $g$ its Eisenstein polynomial over $K_v^0$, so that $\OO_{K_v}=\OO_{K_v^0}[\pi]$ and $\fD_{K_v/\Q_p}=(g'(\pi))$ \cite[Chapter~III, \S6]{Serre}. The module $\Omega_{K_v}=\Omega^1_{\OO_{K_v}/\Z_p}$ of Kähler differentials is cyclic, generated by $d\pi$, and
\[
\Omega_{K_v}=\OO_{K_v}\,d\pi\big/\big(g'(\pi)\,d\pi\big)\cong\OO_{K_v}/\fD_{K_v/\Q_p}
\]
\cite[Chapter~III, \S7, Proposition~14]{Serre}.
In particular, if $K_v/\Q_p$ is tamely ramified, then $\fD_{K_v/\Q_p}=\mathfrak p_{K_v}^{e-1}$ contains $p\OO_{K_v}=\mathfrak p_{K_v}^e$, and so $p\,\Omega_{K_v}=0$.

For $t\in\OO_{K_v}$ let $\Ann(dt)\subseteq\OO_{K_v}$ be the annihilator of $dt\in\Omega_{K_v}$. It is a nonzero ideal, since it contains $\fD_{K_v/\Q_p}$. Define
\[
j(t)=\nu_v\big(\Ann(dt)\big)\in[0,\,\nu_v(\fD_{K_v/\Q_p})],
\]
the normalized valuation of a generator of this ideal. Thus $j(t)=0$ exactly when $dt=0$, and $j(t)$ takes its largest value $\nu_v(\fD_{K_v/\Q_p})$ exactly when $dt$ generates $\Omega_{K_v}$.

\begin{lemma}\label{lem:jformula}
If $t=f(\pi)$ with $f\in\OO_{K_v^0}[X]$, then $j(t)=\big(\nu_v(\fD_{K_v/\Q_p})-\nu_v(f'(\pi))\big)_+$, where $u_+=\max(u,0)$.
\end{lemma}

\begin{proof}
Since $d$ vanishes on $\OO_{K_v^0}$, $dt=f'(\pi)\,d\pi$, which corresponds to the class of $f'(\pi)$ in $\OO_{K_v}/(g'(\pi))$; its annihilator consists of the elements of valuation at least $\nu_v(g'(\pi))-\nu_v(f'(\pi))$.
\end{proof}

\begin{lemma}[Independence of the field]\label{lem:indep}
If $K_v\subseteq L_w$ are finite extensions of $\Q_p$ and $t\in\OO_{K_v}$, then $j(t)$ is the same whether computed in $K_v$ or in $L_w$.
\end{lemma}

\begin{proof}
In the first fundamental sequence $\OO_{L_w}\otimes_{\OO_{K_v}}\Omega_{K_v}\to\Omega_{L_w}\to\Omega^1_{\OO_{L_w}/\OO_{K_v}}\to0$ the three terms are $\OO_{L_w}/\fD_{K_v/\Q_p}\OO_{L_w}$, $\OO_{L_w}/\fD_{L_w/\Q_p}$ and $\OO_{L_w}/\fD_{L_w/K_v}$, so by the transitivity of the different their lengths add up and the first map is injective. Hence the annihilator of $dt$ can be computed in $\OO_{L_w}/\fD_{K_v/\Q_p}\OO_{L_w}$, and Lemma~\ref{lem:jformula} gives the same value.
\end{proof}

So $j(t)$ is an invariant of an integral element $t\in\Qbar_p$, and we omit the field from the notation.

\begin{lemma}\label{lem:jchain}
Let $t$ be integral.
\begin{enumerate}[label=(\alph*)]
\item For $Q\in\Z_p[X]$: $j(Q(t))=\big(j(t)-\nu_v(Q'(t))\big)_+$.
\item If $t$ is a unit, $j(t^{-1})=j(t)$.
\item For $k\ge1$ and $t\ne0$: $j(t^k)=\big(j(t)-\nu_v(k)-(k-1)\nu_v(t)\big)_+$.
\end{enumerate}
\end{lemma}

\begin{proof}
These follow from $d\,Q(t)=Q'(t)\,dt$ and $d(t^{-1})=-t^{-2}dt$, since multiplying $dt$ by $a\in\OO_{K_v}$ lowers the valuation of the annihilator to $(j(t)-\nu_v(a))_+$; for (c) take $Q=X^k$.
\end{proof}

\subsection{The global invariants}
Let $x\in K^\times$ for a number field $K$. For each finite place $v$ put $t_v(x)=x$ if $|x|_v\le1$ and $t_v(x)=x^{-1}$ otherwise, so that $t_v(x)$ is $v$-integral. Define
\[
J(x)=\sum_{v\ \mathrm{finite}}n_v\,j_v\big(t_v(x)\big),\qquad E_K(k)=\sum_{v\ \mathrm{finite}}n_v\big(S_v(K)-\nu_v(k)\big)_+\quad(k\ge1).
\]
$J(x)$ does not depend on the number field $K\ni x$ used to compute it. If $L\supseteq K$ and $w\mid v$, then $t_w(x)=t_v(x)$ and $j_w=j_v$ by Lemma~\ref{lem:indep}, and $\sum_{w\mid v}n_w=n_v$.

The quantity $E_K(k)$ is the part of $D_K$ that is \emph{not absorbed} by $k$. The contribution of $v$ disappears as soon as $\nu_v(k)\ge S_v(K)$, that is, as soon as $k$ is divisible by a high enough power of $p$.

\begin{proposition}\label{prop:Jk}
For $x\in K^\times$ and $k\ge1$,
\[
J(x^k)\le E_K(k),\qquad0\le E_K(k)\le D_K,\qquad E_K(1)=D_K .
\]
\end{proposition}

\begin{proof}
Fix a finite place $v$ and put $t=t_v(x)$. Since $|x^k|_v\le1$ exactly when $|x|_v\le1$, we have $t_v(x^k)=t^k$. Also $\nu_v(t)=|\nu_v(x)|\ge0$. Lemma~\ref{lem:jchain}(c) gives
\[
j_v(t_v(x^k))=\big(j_v(t)-\nu_v(k)-(k-1)|\nu_v(x)|\big)_+\le\big(S_v(K)-\nu_v(k)\big)_+ .
\]
Here we used $j_v(t)\le S_v(K)$, because $t\in K_v$ and $j$ is at most the valuation of the different of $K_v$, and we dropped the nonnegative term $(k-1)|\nu_v(x)|$. Multiply by $n_v$ and sum over $v$ to get $J(x^k)\le E_K(k)$. The other assertions follow from Lemma~\ref{lem:DF}, since $0\le(S_v-\nu_v(k))_+\le S_v$ and $\nu_v(1)=0$.
\end{proof}

\begin{example}
For $K=\Q(\sqrt5)$, $E_K(1)=\frac12\log5$, but $E_K(5)=(\frac12\log5-\log5)_+=0$. Hence $J(x^5)=0$ for every $x\in\Q(\sqrt5)^\times$.
\end{example}

\begin{lemma}[Tower inequality]\label{lem:EL}
For every finite extension $L/K$ and every integer $k\ge1$,
\[
0\le E_L(k)-E_K(k)\le D_{L/K}=D_L-D_K .
\]
\end{lemma}

\begin{proof}
Let $w\mid v\mid p$ be finite places. By Lemma~\ref{lem:tower}, $S_w(L)=S_v(K)+S_w(L/K)$. Since $k\in\Q$, $\nu_w(k)=\nu_v(k)$. For real $a$ and $b\ge0$ we have $(a+b)_+\le a_++b$. Applying this with $a=S_v(K)-\nu_v(k)$ and $b=S_w(L/K)$ gives
\[
\big(S_w(L)-\nu_w(k)\big)_+\le\big(S_v(K)-\nu_v(k)\big)_++S_w(L/K).
\]
Multiply by $n_w$ and sum over all finite $w$. The left side gives $E_L(k)$. Group the first term on the right by the places $v$ below; since $\sum_{w\mid v}n_w=n_v$, it gives $E_K(k)$. The second term gives $D_{L/K}$. For the lower bound, $S_w(L)\ge S_v(K)$ gives $(S_w(L)-\nu_w(k))_+\ge(S_v(K)-\nu_v(k))_+$, and summing gives $E_L(k)\ge E_K(k)$.
\end{proof}

\begin{lemma}[Annihilating integers]\label{lem:annihilate}
\begin{enumerate}[label=\textup{(\alph*)}]
\item For a number field $K$, the integer $q_K=\prod_{p\mid\disc K}p^{\lceil\max_{v\mid p}S_v(K)/\log p\rceil}$ satisfies $E_K(q_K)=0$. If $K/\Q$ is Galois, then $\log q_K\le2D_K$.
\item Let $K/\Q$ be Galois, $q\ge1$ and $t\ge0$ with $E_K(q)\le t$. Then every prime $p\nmid q$ that ramifies in $K$ satisfies $\log p\le2t$, and
\[
Q(q,t)=q\prod_{p\mid q\ \text{or}\ \log p\le2t}p^{\lceil t/\log p\rceil}
\]
satisfies $E_K(Q(q,t))=0$.
\item Let $\mathcal B/\Q$ be Galois of bounded root discriminant. There is an integer $q_{\mathcal B}$ with $E_K(q_{\mathcal B})=0$ for every finite $K\subseteq \mathcal B$. Conversely, any such integer satisfies $D_K\le\log q_{\mathcal B}$ for all finite $K\subseteq \mathcal B$.
\end{enumerate}
\end{lemma}

\begin{proof}
For a Galois field all places above $p$ have the same local different exponent $\delta_p$, so $D_K=\sum_p\delta_p$ and $E_K(k)=\sum_p(\delta_p-v_p(k))_+$. If $p$ ramifies, the different exponent is at least $e-1\ge e/2$ in $\ord$-units, so $\delta_p\ge\frac12\log p$.

(a) The first claim holds by construction. In the Galois case each ramified $p$ has $\delta_p/\log p\ge\frac12$, so $\lceil\delta_p/\log p\rceil\le2\delta_p/\log p$, and $\log q_K\le2\sum_p\delta_p=2D_K$.

(b) Each term $(\delta_p-v_p(q))_+$ is at most $t$. For $p\nmid q$ ramified this gives $\frac12\log p\le\delta_p\le t$. For every $p$ dividing $Q(q,t)$ we have $v_p(Q(q,t))\ge v_p(q)+t\ge\delta_p$, and the other primes are unramified.

(c) Put $D^*=D^*(\mathcal B)$. For a finite Galois layer $K$, every ramified prime satisfies $\frac12\log p\le\delta_p\le D_K\le D^*$. So $q_{\mathcal B}=\prod_{\log p\le2D^*}p^{\lceil D^*/\log p\rceil}$ satisfies $E_K(q_{\mathcal B})=0$ for Galois layers, and for every finite $K\subseteq \mathcal B$ by the lower bound in Lemma~\ref{lem:EL}, since $K$ lies in a Galois layer. Conversely, if $E_K(q)=0$ then $D_K=\sum_vn_vS_v(K)\le\sum_vn_v\nu_v(q)=\log q$.
\end{proof}

\section{The spectral input}\label{sec:OAI}

This section derives Theorem~\ref{thm:OAI} from the absolute spectral height theorem of OpenAI \cite[Theorem~2.1]{OAI}. We follow the definitions of \cite{OAI}, record the choice of data, and carry out the elementary computations, which have been checked independently. The general theorem of \cite{OAI} is used without proof; it is the only external input to the height bounds of this paper.

\subsection{Heights on $\mathbb P^1$}
For $P=[z_0:z_1]\in\mathbb P^1(K)$, $K$ a number field, put
\[
H_2(P)=\frac1{[K:\Q]}\sum_{\sigma:K\hookrightarrow\C}\log\|\sigma(z)\|_2-\sum_{v\ \mathrm{finite}}n_v\min_i\nu_v(z_i),
\]
where $z=(z_0,z_1)$ is any representative; by the product formula this does not depend on the representative. For $y\in\Qbar$ write $H_2(y)=H_2([1:y])$, so that
\[
H_2(y)=\frac1{2[K:\Q]}\sum_{\sigma:K\hookrightarrow\C}\log(1+|\sigma y|^2)+\sum_{v\ \mathrm{finite}}n_v\big(-\nu_v(y)\big)_+ .
\]
This is the height of $[1:y]$ with the Euclidean archimedean metric.

\begin{lemma}\label{lem:H2}
$h(y)\le H_2(y)\le h(y)+\frac12\log2$.
\end{lemma}

\begin{proof}
The finite part equals $\sum_{v\nmid\infty}n_v\log^+|y|_v$. For $w\in\C$ we have $\max(1,|w|)^2\le1+|w|^2\le2\max(1,|w|)^2$. Averaging over the embeddings gives the claim.
\end{proof}

\subsection{The spectral derivative and the invariant $j$}
Let $\C_p$ be the completion of $\Qbar_p$ and $A_{\inf}=W(\OO_{\C_p}^\flat)$ Fontaine's ring \cite{Fon}, with the surjection $\theta:A_{\inf}\to\OO_{\C_p}$ whose kernel is generated by an element $\xi$. For $t\in\OO_{\C_p}$ algebraic over $\Q_p$, let $\langle t\rangle$ be its multiplicative lift and $\tilde t\in A_{\inf}[1/p]/(\xi^2)$ the unique lift satisfying the minimal polynomial of $t$ over $\Q_p$. Write $\tilde t=\langle t\rangle+\xi\,\partial t$ with $\partial t\in\C_p$, the \emph{spectral derivative} of \cite{OAI}.

\begin{lemma}\label{lem:spectral}
For $t$ integral in a finite extension $K_v/\Q_p$,
\begin{equation}\label{eq:spectral}
j(t)=\big(-\nu_v(\partial t)\big)_+ .
\end{equation}
\end{lemma}

\begin{proof}
Let $\pi$ be a uniformizer of $K_v$ with Eisenstein polynomial $g$ over the maximal unramified subfield $K_v^0$. Expanding $g(\tilde\pi)=0$ to first order in $\xi$ gives $g(\langle\pi\rangle)+\xi g'(\langle\pi\rangle)\partial\pi=0$. Since $\theta(g(\langle\pi\rangle))=g(\pi)=0$, we can write $g(\langle\pi\rangle)=\xi U$, and $\theta(U)$ is a unit. Hence $\partial\pi=-\theta(U)/g'(\pi)$ and $\nu_v(\partial\pi)=-\nu_v(\fD_{K_v/\Q_p})$. For $t=f(\pi)$ with $f\in\OO_{K_v^0}[X]$ the chain rule gives $\partial t\equiv f'(\pi)\,\partial\pi\pmod{\OO_{\C_p}}$. Since $(-\nu_v(a))_+=(-\nu_v(b))_+$ whenever $a-b\in\OO_{\C_p}$, Lemma~\ref{lem:jformula} gives the claim.
\end{proof}

\subsection{The specialization}
Let $y\notin\Q$ be algebraic, and let $K$ be a finite Galois extension of $\Q$ containing $y$. The data of \cite[Theorem~2.1]{OAI} are a frequency profile, marks, flag weights and an archimedean metric. We use the reciprocal frequency variable $u$, choose two intervals $J_0\subseteq I\subset(0,\infty)$, and put
\[
a(u)=\mathbf 1_I(u)+\mathbf 1_{J_0}(u),\qquad R(a)=|I|+|J_0|,
\]
where $|\cdot|$ denotes length. We take the marks $[1:y]$, zero flag weights at all finite places, and the Euclidean metric at the archimedean places. The conjugate lines $[1:\sigma y]$ all carry the same mass and there are at least two of them, because $y\notin\Q$; so the stability condition of \cite{OAI} holds. This is where the hypothesis $y\notin\Q$ enters.

\emph{The local pivot term.} At a finite place $v$ over $p$, take the integral chart $t=t_v(y)$. Under Witt Frobenius the first pivot of $(1,t)$ is zero. On its kernel a column has the form $Y_1=-\langle t\rangle Y_2+\xi Z$ with $Y_2,Z\in A_{\inf}$, so the second pivot is $\min(0,\nu_v(\partial t))=-j_v(y)$ by \eqref{eq:spectral}; additional vanishing conditions can only increase its valuation. Writing the frequencies as $z=p^sz_0$ with $1\le z_0<p$, the discounts $p^{-s}$ against $dz_0/z_0^2$ produce the reciprocal frequency measure, and the integrated pivot sum of \cite{OAI} satisfies
\begin{equation}\label{eq:pivot}
V_v^0\ \ge\ -|J_0|\,j_v(y).
\end{equation}

\emph{The contact correction.} For a prime $p$ put
\[
C_p(a)=(\log p)\sum_{j\ge1}\int_0^\infty a(u)\,a(p^ju)\,du,\qquad C(a)=\sum_pC_p(a).
\]

\emph{The archimedean term.} Put $\Gamma=\gamma+\log(2\pi)$ and $f(t)=t\log t$ with $f(0)=0$. Let $I_i=[l_i,r_i]$ be the maximal intervals on which $a$ is constant, of order $m_i$. Then
\begin{equation}\label{eq:Aplus}
\begin{aligned}
A_+(a)={}&\frac12\sum_im_i^2\big(f(r_i)-f(l_i)-f(r_i-l_i)-\Gamma(r_i-l_i)\big)\\
&-\frac12\sum_{i<j}m_im_j\iint_{I_i\times I_j}\frac{du\,dv}{|u-v|}+\frac14\sum_{i,j}m_im_j\iint_{I_i\times I_j}\frac{du\,dv}{u+v}.
\end{aligned}
\end{equation}
This is the upper-sign expression of \cite{OAI}, valid also for nonreal $y$.

With these data, \cite[Theorem~2.1]{OAI} asserts
\[
\sum_vn_v\Big(V_v^0-\frac{C_p(a)}2\Big)\ \le\ R(a)\,H_2(y)+\frac12A_+(a),
\]
the sum running over the finite places $v$ of $K$, with $p$ the prime below $v$.

\begin{proposition}\label{prop:specialized}
Put $\rho=R(a)/(2|J_0|)$ and $b=-\big(A_+(a)+C(a)\big)/(2|J_0|)$. For every algebraic $y\notin\Q$,
\[
J(y)+2\rho H_2(y)\ge b,\qquad\text{hence}\qquad 2h(y)+J(y)\ \ge\ \frac b\rho-\log2 .
\]
\end{proposition}

\begin{proof}
By \eqref{eq:pivot} and $\sum_{v\mid p}n_v=1$, the left side of the inequality of \cite{OAI} is at least $-|J_0|J(y)-\frac12C(a)$. So $-|J_0|J(y)-\frac12C(a)\le R(a)H_2(y)+\frac12A_+(a)$, which is the first claim after dividing by $|J_0|$. Since $J_0\subseteq I$ we have $\rho\ge1$, and $J(y)\ge0$, so $J(y)\ge J(y)/\rho$. Dividing the first claim by $\rho$ gives $J(y)+2H_2(y)\ge b/\rho$, and Lemma~\ref{lem:H2} gives $2H_2(y)\le2h(y)+\log2$.
\end{proof}

\subsection{Evaluation of the constants}
Both integrals in \eqref{eq:Aplus} are elementary. Integrating $f''(t)=1/t$, for cells $[l,r]$ and $[u,w]$ with $r\le u$,
\[
\iint_{[l,r]\times[u,w]}\frac{ds\,dt}{|s-t|}=f(w-l)+f(u-r)-f(u-l)-f(w-r),
\]
and for any two cells
\[
\iint_{[l,r]\times[u,w]}\frac{ds\,dt}{s+t}=f(r+w)+f(l+u)-f(l+w)-f(r+u).
\]

\begin{example}[The basic profile]
For $I=J_0=[1,2]$ there is one cell of order $2$, no contact term (the only possible overlap of $[1,2]$ and $[\frac12,1]$ is a point), and $\rho=1$. Then $A_+(a)=2(2\log2-\Gamma)+(10\log2-6\log3)$, so
\[
b-\log2=\Gamma-8\log2+3\log3=\gamma+\log2\pi-5\log2+3\log\tfrac32=\eta=0.16575\ldots
\]
\end{example}

\begin{proposition}\label{prop:kappa}
For $I=[0.937,\,2.163]$ and $J_0=[1,2]$,
\[
0.215788318572119<\frac b\rho-\log2<0.215788318572120 .
\]
\end{proposition}

\begin{proof}
There are three cells, $[0.937,1]$, $[1,2]$, $[2,2.163]$, of orders $1,2,1$, and $\rho=2.226/2=1.113$. For the contact term only $p=2$ and $j=1$ occur, since $2.163/0.937<3$. On $[0.937,1)$ we have $a(u)=1$ and $a(2u)=2$; on $[1,1.0815]$ we have $a(u)=2$ and $a(2u)=1$; elsewhere $a(u)a(2u)=0$. Hence
\[
C(a)=(\log2)\big(2\cdot0.063+2\cdot0.0815\big)=0.289\,\log2 .
\]
The formulas above give
\[
A_+(a)=-2.2236099562498\ldots,\qquad b=1.0116452105339\ldots,
\]
\[
\frac b\rho-\log2=0.2157883185721192\ldots
\]
For a rigorous enclosure one uses, for $1\le t\le2$ and $z=(t-1)/(t+1)$,
\[
\log t=2\sum_{j=0}^{29}\frac{z^{2j+1}}{2j+1}+R,\qquad0\le R\le\frac{2z^{61}}{61(1-z^2)},
\]
rescaling other arguments by powers of $2$; Machin's formula and alternating arctangent series for $\pi$; and the Euler--Maclaurin formula at $n=40$,
\[
\gamma=H_n-\log n-\frac1{2n}+\frac1{12n^2}-\frac1{120n^4}+\frac1{252n^6}-\frac1{240n^8}+K,\qquad0<K<\frac1{132n^{10}} .
\]
The error bound follows by expanding $1/(n^2+t^2)$ in the integral representation
$2\int_0^\infty t\,dt/\big((n^2+t^2)(e^{2\pi t}-1)\big)=\gamma-H_n+\log n+\frac1{2n}$ and using the even zeta values. These rational interval estimates give the stated enclosure. We do not claim that this profile is optimal.
\end{proof}

\begin{proof}[Proof of Theorem~\ref{thm:OAI}]
The first inequality follows from Propositions~\ref{prop:specialized} and~\ref{prop:kappa}. For the second, let $x\in K^\times$ have infinite order and $k\ge1$. If $y=x^k\notin\Q$, then $2kh(x)+J(x^k)=2h(y)+J(y)>\kappa$, and $J(x^k)\le E_K(k)$ by Proposition~\ref{prop:Jk}. If $x^k\in\Q$, then $x^k\ne0,\pm1$, so $kh(x)=h(x^k)\ge\log2>\kappa/2$.
\end{proof}

\begin{example}[Consistency]
For $\alpha=2^{1/n}$ with $n\ge2$ we have $h(\alpha)=(\log2)/n\to0$, so the inequality is carried by $J(\alpha)$. The prime $2$ is totally ramified in $\Q(\alpha)$ with one place above it, and $\alpha$ is a uniformizer there, so Lemma~\ref{lem:jformula} with $f(X)=X$ gives $J(\alpha)\ge(1-\frac1n)\log2$. Hence $2h(\alpha)+J(\alpha)>\log2>\kappa$: the small height is compensated by the ramification that $\alpha$ sees.
\end{example}

\section{A discriminant--height inequality}\label{sec:disch}

This section is unconditional. It shows that a field generated by an element of small height, all of whose small powers still generate the field, has small relative root discriminant. The idea is to compare two expressions for a weighted product of discriminants of the powers $y,y^2,\dots,y^{T-1}$:
\begin{itemize}
\item the product formula says that the weighted sum of its logarithms over all places is $0$;
\item local estimates bound it above at every place, by the height at the infinite places, and by the height minus the relative discriminant at the finite places.
\end{itemize}

\subsection{Weights and a homogeneous Vandermonde determinant}
Fix an integer $T\ge2$ and put
\[
N=\binom T2,\qquad w_j=\frac{T-j}N\quad(1\le j<T),\qquad A=\frac{T-2}3 .
\]
Then
\begin{equation}\label{eq:weights}
\sum_{j=1}^{T-1}w_j=1,\qquad\sum_{j=1}^{T-1}jw_j=\frac{T+1}3,\qquad\sum_jjw_j+A=\frac{2T-1}3\le T-1 .
\end{equation}
Indeed $\sum_{j=1}^{T-1}(T-j)=N$, and
\[
\sum_{j=1}^{T-1}j(T-j)=T\cdot\frac{T(T-1)}2-\frac{(T-1)T(2T-1)}6=\frac{T(T-1)(T+1)}6 .
\]
The last inequality in \eqref{eq:weights} is $2T-1\le3T-3$, that is, $T\ge2$. For $x,z$ in a valued field, define
\[
V_v(x,z)=\sum_{j=1}^{T-1}w_j\log|x^j-z^j|_v+A\log|xz|_v .
\]

\begin{lemma}\label{lem:det}
Let $\mathbf H$ be the $T\times T$ matrix with rows indexed by $a=0,\dots,T-1$, columns indexed by $i=0,\dots,T-1$, and entries $\mathbf H_{a,i}=x^{ai}z^{a(T-1-i)}$. Then
\[
\det \mathbf H=\pm\prod_{0\le a<c<T}(xz)^a\big(x^{c-a}-z^{c-a}\big),\qquad\frac1N\log|\det \mathbf H|_v=V_v(x,z).
\]
In particular $\det \mathbf H\ne0$ if $xz\ne0$ and $x^j\ne z^j$ for $1\le j<T$.
\end{lemma}

\begin{proof}
For indeterminates $X_a,Z_a$, the matrix with rows $(X_a^iZ_a^{T-1-i})_{i=0}^{T-1}$ has the homogeneous Vandermonde determinant $\pm\prod_{a<c}(X_cZ_a-X_aZ_c)$. This follows from the ordinary Vandermonde determinant after dividing row $a$ by $Z_a^{T-1}$. Substituting $X_a=x^a$ and $Z_a=z^a$ gives
\[
X_cZ_a-X_aZ_c=x^cz^a-x^az^c=(xz)^a(x^{c-a}-z^{c-a}).
\]
For each $j\in\{1,\dots,T-1\}$ there are exactly $T-j$ pairs $a<c$ with $c-a=j$. The total exponent of $xz$ is
\[
\sum_{0\le a<c<T}a=\sum_{a=0}^{T-1}a(T-1-a)=\frac{T(T-1)(T-2)}6=NA .
\]
So $\log|\det \mathbf H|_v=\sum_j(T-j)\log|x^j-z^j|_v+NA\log|xz|_v$, and dividing by $N$ gives $V_v(x,z)$.
\end{proof}

\subsection{The archimedean estimate}

\begin{lemma}\label{lem:arch}
For $x,z\in\C$ with $xz\ne0$, and $M_x=\max(1,|x|)$, $M_z=\max(1,|z|)$,
\[
V_\infty(x,z)\le\frac{\log T}{T-1}+(T-1)\log(M_xM_z).
\]
\end{lemma}

\begin{proof}
The entry $\mathbf H_{a,i}$ has modulus $|x|^{ai}|z|^{a(T-1-i)}\le M_x^{ai}M_z^{a(T-1-i)}$. Since $a\le T-1$, every entry of column $i$ has modulus at most $M_x^{(T-1)i}M_z^{(T-1)(T-1-i)}$. So column $i$ has Euclidean norm at most $\sqrt T$ times this. By Hadamard's inequality, $|\det \mathbf H|$ is at most the product of the Euclidean norms of the columns. Hence
\begin{align*}
\log|\det \mathbf H|&\le\frac T2\log T+(T-1)\sum_{i=0}^{T-1}\big(i\log M_x+(T-1-i)\log M_z\big)\\&=\frac T2\log T+\frac{T(T-1)^2}2\log(M_xM_z),
\end{align*}
using $\sum_{i=0}^{T-1}i=T(T-1)/2$. Divide by $N=T(T-1)/2$ and use Lemma~\ref{lem:det}.
\end{proof}

\subsection{The theorem}

\begin{theorem}[Discriminant--height inequality]\label{thm:DLF}
Let $K$ be a number field, $y\ne0$ algebraic, $L=K(y)$ and $b=[L:K]$. Let $T\ge2$, and suppose that $K(y^j)=L$ for $1\le j<T$. Then
\[
D_{L/K}\ \le\ (b-1)\Big(\frac{\log T}{T-1}+2(T-1)h(y)\Big).
\]
\end{theorem}

\begin{proof}
If $b=1$, both sides vanish, so assume $b\ge2$.

\emph{Setup.} For each place $v$ of $K$ fix an embedding of $K$ into an algebraic closure $\overline{K_v}$, and extend $|\cdot|_v$ to $\overline{K_v}$. Let $\sigma_1,\dots,\sigma_b$ be the embeddings of $L$ into $\overline{K_v}$ extending it, and put $y_i=\sigma_i(y)$ and $M_i=\max(1,|y_i|_v)$. For $j<T$, $y^j$ generates $L$ over $K$, so its minimal polynomial over $K$ has degree $b$ and roots $y_1^j,\dots,y_b^j$. In particular these are distinct, and $y_i\ne0$. By Lemma~\ref{lem:det}, all the quantities $V_v(y_i,y_l)$ with $i\ne l$ are finite. Put
\[
\mathcal V_v=2\sum_{i<l}V_v(y_i,y_l).
\]

\emph{Step 1: infinite places.} Let $v$ be infinite. Apply Lemma~\ref{lem:arch} to each of the $\binom b2$ pairs $i<l$ and add. Each index $i$ occurs in exactly $b-1$ pairs, so the terms $(T-1)\log(M_iM_l)$ add up to $(T-1)(b-1)\sum_i\log M_i$. Multiplying by $2$,
\begin{equation}\label{eq:B1}
\mathcal V_v\le b(b-1)\frac{\log T}{T-1}+2(T-1)(b-1)\sum_i\log M_i .
\end{equation}

\emph{Step 2: finite places.} Let $v$ be finite. The ring $\OO_{L,v}=\OO_L\otimes_{\OO_K}\OO_{K_v}\cong\prod_{w\mid v}\OO_{L_w}$ is a free $\OO_{K_v}$-module of rank $b$, and its discriminant is generated by $\fd_{L/K}$. Choose a basis $\omega_1,\dots,\omega_b$. Then $\det(\sigma_i(\omega_l))^2$ generates $\fd_{L/K}\OO_{K_v}$, so
\[
\big|\det(\sigma_i(\omega_l))\big|_v^2=|\fd_{L/K}|_v=e^{-\nu_v(\fd_{L/K})},
\]
where $\nu_v(\fd_{L/K})$ is the valuation of a local generator.

To produce integral elements out of powers of $y$, define $c\in\prod_{w\mid v}L_w$ componentwise: $c=1$ in the components where $|y|_w\le1$, and $c=y^{-1}$ in the components where $|y|_w>1$. Each embedding $\sigma_i$ factors through exactly one component $L_w$, and induces on it the absolute value $|\cdot|_w$. So $c_i=\sigma_i(c)$ satisfies $|c_i|_v=M_i^{-1}$.

Fix $1\le j<T$ and consider the $b$ elements
\[
u_a=c^{\,j(b-1)}y^{ja}\qquad(a=0,\dots,b-1).
\]
They are integral in every component. Where $|y|_w\le1$ we have $u_a=y^{ja}$. Where $|y|_w>1$ we have $u_a=y^{j(a-b+1)}$ with $a-b+1\le0$, so $|u_a|_w\le1$. Hence $u_a\in \OO_{L,v}$, and we can write $u_a=\sum_lm_{a,l}\omega_l$ with $m_{a,l}\in\OO_{K_v}$. Then
\[
\det(\sigma_i(u_a))_{i,a}=\det(m_{a,l})\cdot\det(\sigma_i(\omega_l)),\qquad|\det(m_{a,l})|_v\le1 .
\]
On the other hand, $\sigma_i(u_a)=c_i^{\,j(b-1)}(y_i^j)^a$. Factoring $c_i^{\,j(b-1)}$ out of row $i$ leaves a Vandermonde matrix in the $y_i^j$, so
\[
\det(\sigma_i(u_a))=\prod_ic_i^{\,j(b-1)}\cdot\det\big((y_i^j)^a\big)=\pm\prod_ic_i^{\,j(b-1)}\prod_{i<l}(y_l^j-y_i^j).
\]
This is nonzero because the $y_i^j$ are distinct. Comparing the two expressions and taking $2\log|\cdot|_v$,
\[
-2j(b-1)\sum_i\log M_i+2\sum_{i<l}\log|y_i^j-y_l^j|_v\le-\nu_v(\fd_{L/K}).
\]
Multiply by $w_j$ and sum over $j$, using $\sum_jw_j=1$ and $\sum_jjw_j=\frac{T+1}3$. Then add
\[
2A\sum_{i<l}\log|y_iy_l|_v=2A(b-1)\sum_i\log|y_i|_v\le2A(b-1)\sum_i\log M_i
\]
to both sides. By \eqref{eq:weights}, the total coefficient of $\sum_i\log M_i$ is $2(b-1)\frac{2T-1}3\le2(b-1)(T-1)$. Since $\log M_i\ge0$,
\begin{equation}\label{eq:B2}
\mathcal V_v\le-\nu_v(\fd_{L/K})+2(T-1)(b-1)\sum_i\log M_i .
\end{equation}

\emph{Step 3: the product formula.} For $1\le j<T$, the discriminant $\Delta_j=\prod_{i<l}(y_i^j-y_l^j)^2$ of the minimal polynomial of $y^j$ over $K$ is a nonzero element of $K$. Also $\prod_iy_i=N_{L/K}(y)\in K^\times$. At every place $v$, by the definition of $V_v$,
\[
\mathcal V_v=\sum_jw_j\log|\Delta_j|_v+2A(b-1)\log|N_{L/K}(y)|_v .
\]
These elements do not depend on the choice of embeddings. Applying the product formula in $K$ to each $\Delta_j$ and to $N_{L/K}(y)$,
\begin{equation}\label{eq:prod}
\sum_vn_v\mathcal V_v=0 .
\end{equation}

\emph{Step 4: summation.} Multiply \eqref{eq:B1} and \eqref{eq:B2} by $n_v$ and sum over all places. By \eqref{eq:prod} the left side is $0$. Using $\sum_{v\mid\infty}n_v=1$,
\[
0\le-\sum_{v\ \mathrm{finite}}n_v\nu_v(\fd_{L/K})+b(b-1)\frac{\log T}{T-1}+2(T-1)(b-1)\sum_vn_v\sum_i\log M_i .
\]
By Lemma~\ref{lem:tower}, the first sum equals $bD_{L/K}$. For the last sum, exactly $[L_w:K_v]$ of the embeddings $\sigma_i$ factor through each $L_w$ with $w\mid v$, and all of them give $|y_i|_v=|y|_w$. Since $n_v[L_w:K_v]=bn_w$,
\[
\sum_vn_v\sum_i\log M_i=\sum_v\sum_{w\mid v}n_v[L_w:K_v]\log^+|y|_w=b\sum_wn_w\log^+|y|_w=b\,h(y).
\]
So $0\le-bD_{L/K}+b(b-1)\frac{\log T}{T-1}+2b(b-1)(T-1)h(y)$, and dividing by $b$ gives the claim.
\end{proof}

\begin{remark}\label{rem:DLFsharp}
\begin{enumerate}[label=(\alph*),leftmargin=*]
\item \emph{Sharpness for $T=2$.} Take $K=\Q$ and $y=i$, so $b=2$ and $h(y)=0$. For $T=2$ the hypothesis holds trivially, and the bound reads $D_{\Q(i)}\le\log2$. This is an equality, since $\disc\Q(i)=-4$.
\item \emph{The hypothesis on powers is necessary.} For the same $y=i$ and $T=3$, the bound would read $D_{\Q(i)}\le\frac12\log3=0.549\ldots$, which is false, since $D_{\Q(i)}=\log2=0.693\ldots$ Here $K(y^2)=\Q\ne L$, so the hypothesis fails and $\Delta_2=0$. Similarly $y=e^{2\pi i/3}$ and $T=4$ give $D_{\Q(\sqrt{-3})}=\frac12\log3>\frac13\log4$.
\item \emph{The trade-off in $T$.} A large $T$ makes the archimedean loss $\frac{\log T}{T-1}$ small but multiplies the height by $2(T-1)$. In the applications $T$ is fixed in advance in terms of the relative degree only.
\end{enumerate}
\end{remark}

\section{Power-stable generators}\label{sec:stable}

A generator may lose degree when raised to a power: $(\sqrt[3]2)^3=2$ does not generate $\Q(\sqrt[3]2)$. The following lemma passes to an element all of whose powers generate the same field, without increasing the product of degree and height.

\begin{lemma}\label{lem:stable}
Let $K$ be a number field, $x\ne0$ not a root of unity, and $r=[K(x):K]$. There is $y\in K(x)^\times$, not a root of unity, such that
\[
b=[K(y):K]\le r,\qquad K(y^j)=K(y)\ \text{for all }j\ge1,\qquad b\,h(y)\le r\,h(x).
\]
\end{lemma}

\begin{proof}
We construct a finite sequence $x=x_0,x_1,\dots$ in $K(x)^\times$ of elements that are not roots of unity, with strictly decreasing degrees $r_m=[K(x_m):K]$ and $r_mh(x_m)\le rh(x)$. It holds for $m=0$.

Suppose $x_m$ has been constructed. If $K(x_m^j)=K(x_m)$ for all $j\ge1$, stop and put $y=x_m$. Otherwise choose $j\ge1$ such that $L'=K(x_m^j)$ is a proper subfield of $L=K(x_m)$, and put $s=[L:L']>1$. Let $\sigma_1,\dots,\sigma_s$ be the embeddings of $L$ into $\Qbar$ over $L'$; there are exactly $s$ of them, since we are in characteristic zero. For each $i$,
\[
\sigma_i(x_m)^j=\sigma_i(x_m^j)=x_m^j ,
\]
because $x_m^j\in L'$. So $\zeta_i=\sigma_i(x_m)/x_m$ is a $j$-th root of unity. Put
\[
x_{m+1}=N_{L/L'}(x_m)=\prod_{i=1}^s\sigma_i(x_m)=\zeta\,x_m^s,\qquad\zeta=\prod_i\zeta_i .
\]
Then $x_{m+1}\in L'\subseteq K(x)$ and $x_{m+1}\ne0$. It is not a root of unity, since otherwise $x_m^s$, and hence $x_m$, would be one. The height is insensitive to multiplication by roots of unity, so $h(x_{m+1})=h(x_m^s)=sh(x_m)$. Also $r_{m+1}\le[L':K]=r_m/s<r_m$. Therefore
\[
r_{m+1}h(x_{m+1})\le\frac{r_m}s\cdot sh(x_m)=r_mh(x_m)\le rh(x).
\]
Since the degrees strictly decrease, the process stops after finitely many steps. The final $y$ has all the required properties, with $b=r_m\le r$.
\end{proof}

\begin{lemma}[Norm descent; Chen {\cite[\S4.1]{OAI2}}]\label{lem:normdescent}
Let $x\in\Qbar^\times$ have infinite order and $n=n(x)$. There are $j\ge1$ with $K=\Q(x^j)$ of degree $n$, and a power-stable $\beta\in K$ with
\[
\Q(\beta)=K,\qquad h(\beta)=\frac{m(x)}n,\qquad[\cF(\beta):\cF]=[\cF(x^j):\cF]\le[\cF(x):\cF]
\]
for every field $\cF\subseteq\Qbar$. Moreover $K\subseteq\Q(x^a)$ for every $a\ge1$.
\end{lemma}

\begin{proof}
Take $j$ divisible by the orders of all torsion quotients of conjugates of $x$. Two conjugates then have the same $j$-th power exactly when their quotient is torsion. Every other power separates at least these classes, and the stabilizer of $x^a$ fixes $x^j$, since $\sigma(x^a)=x^a$ makes $\sigma(x)/x$ torsion. So $j$ realizes the minimum $n$, and $K=\Q(x^j)\subseteq\Q(x^a)$ for all $a$. With $b=[\Q(x):K]$ put $\beta=N_{\Q(x)/K}(x)=\zeta x^b$; here $\zeta^j=1$, since every conjugate of $x$ over $K$ has the same $j$-th power as $x$. For every $a\ge1$, $(\beta^a)^j=x^{abj}$ generates $K$, as it lies in $K$ and generates a field containing $K$; so every positive power of $\beta$ generates $K$, and $\beta$ is power-stable of degree $n$. Since $d(x)=bn$, $h(\beta)=bh(x)=m(x)/n$. Finally $\cF(\beta)=\cF(K)=\cF(x^j)\subseteq\cF(x)$.
\end{proof}

\section{The key estimate and fields of bounded root discriminant}\label{sec:key}

\begin{theorem}[Key estimate]\label{thm:key}
Assume \cite[Theorem~2.1]{OAI}. Let $K$ be a number field, $x\in\Qbar^\times$ of infinite order, and $r=[K(x):K]$. For all integers $k\ge1$ and $T\ge2$,
\[
h(x)\ \ge\ \min_{1\le b\le r}\frac{b\Big[\kappa-E_K(k)-(b-1)\frac{\log T}{T-1}\Big]_+}{2r\big(k+(b-1)(T-1)\big)} .
\]
In particular
\[
h(x)\ \ge\ \frac{\Big[\kappa-E_K(k)-(r-1)\frac{\log T}{T-1}\Big]_+}{2r\max(k,T-1)} .
\]
\end{theorem}

\begin{proof}
By Lemma~\ref{lem:stable}, choose $y\in K(x)^\times$ of infinite order with $b=[K(y):K]\le r$, all positive powers of $y$ generating $L=K(y)$, and $bh(y)\le rh(x)$. Theorem~\ref{thm:OAI} applied to $y\in L$ gives $\kappa<2kh(y)+E_L(k)$. By Lemma~\ref{lem:EL}, $E_L(k)\le E_K(k)+D_L-D_K$. Since every power of $y$ generates $L$, Theorem~\ref{thm:DLF} applies with any $T$ and gives
\[
\kappa<E_K(k)+(b-1)\frac{\log T}{T-1}+2\big(k+(b-1)(T-1)\big)h(y).
\]
Solving for $h(y)$, using $h(y)\ge0$ when the bracket is negative, and $h(x)\ge bh(y)/r$, gives the term indexed by $b$. For the second inequality note that the bracket for $b$ is at least the bracket for $r$, and $k+(b-1)(T-1)\le b\max(k,T-1)$.
\end{proof}

The following form is convenient for normal closures, where the truncated different of the base is small but not zero.

\begin{corollary}[Relative height bound]\label{cor:relative}
Assume \cite[Theorem~2.1]{OAI}. Let $K$ be a number field and $q\ge1$ an integer with $E_K(q)\le\theta<\kappa$. Let $R\ge1$ and let $W\ge2$ be an integer with $(R-1)\frac{\log W}{W-1}\le\frac{\kappa-\theta}2$. Then every $z\in\Qbar^\times$ of infinite order with $[K(z):K]\le R$ satisfies
\[
h(z)\ \ge\ \frac{\kappa-\theta}{4R\max(q,W-1)} .
\]
One may take $W=1+\lceil(2R/(\kappa-\theta))^2\rceil$; then the bound is $\gg_{q,\theta}(R+1)^{-3}$. We write $c(q,\theta,R)$ for the bound with this choice of $W$.
\end{corollary}

\begin{proof}
Apply the second inequality of Theorem~\ref{thm:key} with $k=q$, $T=W$ and $r=[K(z):K]\le R$. The bracket is at least $\kappa-\theta-\frac{\kappa-\theta}2=\frac{\kappa-\theta}2$, and the denominator is at most $2R\max(q,W-1)$. For the choice of $W$, put $t=W-1\ge(2R/(\kappa-\theta))^2$; since $\log(1+t)\le\sqrt t$ for $t\ge0$, we get $(R-1)\log W/(W-1)\le R/\sqrt t\le(\kappa-\theta)/2$.
\end{proof}

By Lemma~\ref{lem:EL}, Corollary~\ref{cor:relative} applies to an infinite union $\mathcal B$ of number fields with $\sup E_K(q)\le\theta$: for $z$ with $[\mathcal B(z):\mathcal B]\le R$ one works in a finite layer containing the coefficients of the minimal polynomial of $z$ over $\mathcal B$.

\begin{proof}[Proof of Theorem~A]
Write $D^*=D^*(\cF)$. The integer $N_0$ satisfies $\nu_v(N_0)\ge S_v(K_0)$ at every finite place $v$ of $K_0$: for $p\mid\disc K_0$ by construction, and otherwise $S_v(K_0)=0$. So $E_{K_0}(N_0)=0$. For every finite $K$ with $K_0\subseteq K\subseteq\cF$, Lemma~\ref{lem:EL} gives
\[
E_K(N_0)\le E_{K_0}(N_0)+D_K-D_{K_0}\le D^*-D_{K_0}<\frac\kappa3 .
\]
This is the only place where bounded root discriminant is used: one integer $N_0$ makes the unabsorbed different small uniformly in $K$.

Let $x$ have infinite order with $r=[\cF(x):\cF]\le R$, let $g=X^r+a_{r-1}X^{r-1}+\dots+a_0$ be its minimal polynomial over $\cF$, and put $K=K_0(a_0,\dots,a_{r-1})$. This is a number field with $K_0\subseteq K\subseteq\cF$, and $g$ is irreducible over $K$, being irreducible over the larger field $\cF$; so $[K(x):K]=r$. Theorem~\ref{thm:key} with $k=N_0$ and $T=W_R$ gives
\[
h(x)\ge\frac{\kappa-\frac\kappa3-\frac\kappa3}{2R\max(N_0,W_R-1)}=\frac\kappa{6R\max(N_0,W_R-1)} .\qedhere
\]
\end{proof}

\begin{proof}[Proof of Corollary~B]
For $x\in\cF^\times$ of infinite order put $K=K_0(x)$. As above $E_K(N_0)<\kappa/3$, and Theorem~\ref{thm:OAI} gives $2N_0h(x)>\kappa-E_K(N_0)>2\kappa/3$.
\end{proof}

\begin{proof}[Proof of Corollary~C]
Let $x\in K_S^t$ have infinite order, $K=\Q(x)$ and $N=N_S$. For a finite place $v\mid p$ of $K$, $S_v(K)=0$ if $p\notin S$, and $S_v(K)<\log p\le \nu_v(N)$ if $p\in S$, by Lemma~\ref{lem:tame}. So $E_K(N)=0$. Differentially: $p$ kills $\Omega_{K_v}$ for $p\in S$, and $d(t^N)=Nt^{N-1}dt$. Theorem~\ref{thm:OAI} gives $2Nh(x)>\kappa$, and $\kappa/2=0.10789415\ldots>0.107894$.
\end{proof}

\begin{remark}
Corollary~C improves the bound $\eta/(2N_S)>0.082875/N_S$ from the basic profile by the factor $\kappa/\eta=1.3018\ldots$.
\end{remark}

\section{Ramification in permutation actions}\label{sec:perm}

In this section we compare truncated differents of different fields inside a Galois extension through the permutation actions of the Galois group on embeddings. For a finite group $G$ acting on a nonempty finite set $X$ and $g\in G$ put
\[
f_X(g)=\frac{\#\{x\in X:\ gx\ne x\}}{|X|},
\]
the fraction of points moved by $g$. We allow actions with kernel.

\subsection{Comparison of truncated differents}

\begin{lemma}[Chen {\cite[Lemma~6.2]{OAI2}}]\label{lem:compare}
Let $M/\Q$ be a finite Galois extension with group $G$, let $K,L\subseteq M$, and let $X$, $Z$ be the sets of embeddings of $K$, $L$ into $M$, with the action of $G$ by composition. If $f_Z(g)\le Cf_X(g)$ for all $g$ in the inertia groups at a prime $p$, then the contributions of $p$ satisfy
\[
E_L(N^2)_p\ \le\ C\,E_K(N)_p\qquad(N\ge1),
\]
where $E_K(N)_p=\sum_{v\mid p}n_v(S_v(K)-\nu_v(N))_+$. In particular, if $f_Z\le Cf_X$ on all of $G$, then $E_L(N^2)\le CE_K(N)$.
\end{lemma}

\begin{proof}
Fix a place $P$ of $M$ over $p$, and let $I_i$, $i\ge0$, be the lower ramification groups of $M_P/\Q_p$, starting with inertia $I_0$. Concatenate intervals of lengths $|I_i|/|I_0|$ in increasing order of $i$, and let $I(u)=I_i$ for $u$ in the $i$-th interval. For an embedding $x$ of $K$ let $w(x)$ be the place of $K$ induced via $P$, $G_x=\Gal(M/x(K))$, and
\[
F_x(u)=1-\frac1{|I(u)x|} .
\]
Hilbert's formula for the different of $M_P/\Q_p$ and of $M_P/x(K)_{w(x)}$, whose ramification groups are $I_i\cap G_x$ since lower numbering is compatible with subgroups \cite[Chapter~IV, \S1]{Serre}, together with transitivity of the different, gives
\[
\frac{S_{w(x)}(K)}{\log p}=\frac1{|I_0|}\sum_{i\ge0}\big(|I_i|-|I_i\cap G_x|\big)=\int_0^\infty F_x(u)\,du ,
\]
the second equality because $|I_i|/|I_i\cap G_x|$ is the orbit length. A uniformly chosen embedding induces the place $w$ with probability $n_w$, since exactly $[K_w:\Q_p]$ embeddings give $w$. Counting pairs $(g,x)$ with $gx\ne x$ (Burnside's lemma) gives
\[
\mathbb E_{x\in X}F_x(u)=\frac1{|I(u)|}\sum_{g\in I(u)}f_X(g) .
\]
Each $F_x$ is nonincreasing, takes values in $[0,1]$, and is at least $\frac12$ where it is positive. With $a=\ord_pN$ we therefore have
\[
\Big(\int_0^\infty F_x-2a\Big)_+\ \le\ \int_{2a}^\infty F_x\ \le\ \Big(\int_0^\infty F_x-a\Big)_+ .
\]
The left inequality holds because $F_x\le1$. For the right one, a positive tail forces $F_x>0$, hence $F_x\ge\frac12$, on $[0,2a)$, so the integral over $[0,2a]$ is at least $a$. The same holds for $Z$. Average the left inequality over $Z$, compare the tails by $f_Z\le Cf_X$ on each $I(u)$, and average the right inequality over $X$. Multiplying by $\log p$ gives the claim.
\end{proof}

\begin{lemma}[Joint faithfulness]\label{lem:joint}
Let $\{K_i\}$ be a family of number fields with $E_{K_i}(q)=0$ for all $i$. Then $E_K(q^2)=0$ for every finite subfield $K$ of the compositum of the normal closures of the $K_i$.
\end{lemma}

\begin{proof}
Let $M$ be a finite compositum of normal closures $\widetilde K_1,\dots,\widetilde K_m$ containing $K$. In the proof of Lemma~\ref{lem:compare}, $E_{K_i}(q)=0$ makes every tail $\int_{2a}^\infty F_x$ vanish on the embedding set of $K_i$. So for all $u>2a$, apart from interval endpoints, $I(u)$ fixes every embedding of every $K_i$. These actions are jointly faithful on $M$, so $I(u)=1$. Hence the tail also vanishes for the regular action, that is, for the embeddings of $M$ itself, and $S_w(M)\le2a\log p$. So $E_M(q^2)=0$, and $E_K(q^2)\le E_M(q^2)=0$ by Lemma~\ref{lem:EL}.
\end{proof}

\begin{corollary}\label{cor:eps0}
Let $\mathcal H$ be as in Theorem~F with $\varepsilon=0$. Every $x$ of infinite order with $[\mathcal H(x):\mathcal H]\le R$ satisfies $h(x)\ge c(N^2,0,R)$.
\end{corollary}

\begin{proof}
Apply Corollary~\ref{cor:relative} with $q=N^2$, $\theta=0$, in a finite compositum $M$ of input normal closures containing the coefficients of the minimal polynomial of $x$ over $\mathcal H$; $E_M(N^2)=0$ by Lemma~\ref{lem:joint}.
\end{proof}

\begin{lemma}[Selection, Chen {\cite[\S7.1]{OAI2}}]\label{lem:select}
Let $G$ be a finite group, $\pi:G\to Q$ a homomorphism, and $D\trianglelefteq Q$ a nontrivial perfect subgroup contained in every nontrivial normal subgroup of $Q$ normalized by $\pi(G)$. If $K_1,\dots,K_m\trianglelefteq G$ satisfy $\bigcap_jK_j\subseteq\ker\pi$, then $\pi(K_j)=1$ for some $j$.
\end{lemma}

\begin{proof}
For $m=1$ this is the hypothesis. Otherwise suppose every $\pi(K_j)\ne1$; then each contains $D$. The iterated commutator $[[\cdots[K_1,K_2],\dots],K_m]$ lies in $\bigcap_jK_j$ by normality, so its image is trivial. But its image contains $[[\cdots[D,D],\dots],D]=D\ne1$, since $D$ is perfect.
\end{proof}

\subsection{Ordered pairs in blocks}

\begin{lemma}\label{lem:pairs}
Let $G$ act transitively on a set $\Lambda$ which is a union of blocks of size $k$ permuted by $G$, and suppose the image of $G$ contains the product of the alternating groups on the individual blocks. Let $Z$ be the set of ordered pairs of distinct letters within a common block. If $G$ acts transitively on $X$ and $\ker(G\curvearrowright X)$ acts trivially on $\Lambda$, then, uniformly in all these data,
\[
f_Z(g)\le\big(3+o_{k\to\infty}(1)\big)f_X(g)\qquad(g\in G).
\]
\end{lemma}

\begin{proof}
We may take $k\ge8$. The group acts transitively on $Z$ by hypothesis. Put $D=\max f_Z(g)/f_X(g)$ over $g$ with $f_X(g)>0$; if $f_X(g)=0$ then $g$ acts trivially on $\Lambda$ and $f_Z(g)=0$. Choose a maximizer $g$, let $h$ be a uniformly random conjugate of $g$, and put $c=(hg)^{-1}gh$.

\emph{Upper bound.} Let $I$ be the intersection of the supports of $g$ and $h$ on $X$. If $c$ moves a point $x$, then $x\in I\cup g^{-1}I\cup h^{-1}I$: if only $g$ moves $x$, then $h$ must move $gx$, and symmetrically. By transitivity each point is moved by $h$ with probability $f_X(g)$, so
\[
\mathbb Ef_Z(c)\le D\,\mathbb Ef_X(c)\le3D\,\frac{\mathbb E|I|}{|X|}=3Df_X(g)^2 .
\]

\emph{Lower bound.} We show
\begin{equation}\label{eq:pairslower}
\mathbb Ef_Z(c)\ge(1-o(1))f_Z(g)^2 .
\end{equation}
Fix a block $B$. Condition on the block permutation of $h$, and, if it preserves $B$, on the fraction $u$ of letters of $B$ that $h$ moves. The conditional law is invariant under conjugation by all even permutations within blocks.

For a letter $y$ moved by $g$ put $z=gy$. Given that $h$ moves $y$, the probability that $ghy=hgy$ is $O(1/k)$. Indeed $w=hy$ is uniform in the target block with $y$ excluded; the event $gw=y$ costs at most $1/(k-1)$; $gw=z$ is impossible; and $gw=w$ would preclude $hz=gw$. In the remaining case $gw\notin\{y,z,w\}$, and conditional on $w$ the law of $hz$ is invariant under the even permutations fixing $y,z,w$, so its mass at $gw$ is at most $1/(k-3)$.

Write $f_{Z,B}$ for the moved fraction among pairs based in $B$. If $g$ or $h$ sends $B$ to a different block, each pair moved by both has a coordinate moved by both. Applying the preceding estimate to each coordinate and summing, and noting that the sum of the joint movement probabilities of the two coordinates is at most twice that of the pair, we get
\[
\mathbb E\big[f_{Z,B}(c)\mid\text{conditions}\big]\ge(1-O(1/k))f_{Z,B}(g)f_{Z,B}(h),
\]
using conditional symmetry for a random pair.

If both $g$ and $h$ preserve $B$, let $t$ and $w_0$ be the fractions of letters of $B$ moved by $g$ and by $c$. In expectation a fraction $tu$ is moved by both, and all but $O(tu/k)$ of it is moved by $c$. If only $g$ moves a letter, $c$ moves it exactly when $h$ moves its image under $g$, contributing $t(1-u)ku/(k-1)$ in expectation; symmetrically for $h$. Thus
\[
\mathbb Ew_0=v+O(tu/k),\qquad v=tu(3-t-u),\qquad\mathbb Ew_0^2\le v^2+o(tu).
\]
For the second moment: the size $I_0$ of the intersection of the supports in $B$ is hypergeometric with mean $ktu$ and variance at most $ktu$, and $w_0\le3I_0/k$, so $\mathbb Ew_0^2\le9((tu)^2+tu/k)$, which suffices when $tu\le k^{-1/2}$. Otherwise the conditional law on $B$ is a mixture of alternating conjugacy classes. In a full symmetric class generate a conjugate by a uniform random permutation; changing that permutation by a transposition changes $h$ on at most four inputs and $w_0$ by at most $8/k$. Revealing images successively, the choices at each step have completions coupled by a transposition, so the Doob martingale has total variance at most $64/k$. Restricting to one parity at most doubles the second moment about the full-class mean, which is $v+O(tu/k)$ by the first-moment computation. This gives the estimate also for mixtures.

The fraction of ordered pairs moved, at a letter fraction $t$, is
\[
\Phi_k(t)=2t-t^2+\frac{t(1-t)}{k-1} .
\]
We have $v(2-v)\ge(2t-t^2)(2u-u^2)$: with $\alpha=1-t$, $\beta=1-u$ the difference equals $tu$ times
\[
\alpha^3(1-\beta)+\beta^3(1-\alpha)+\alpha\beta(\alpha+\beta)+\alpha^2(1-\beta^2)+\beta^2(1-\alpha^2)\ \ge0 .
\]
Hence $\mathbb E\Phi_k(w_0)\ge(1-o(1))\Phi_k(t)\Phi_k(u)$, since $\Phi_k(t)\Phi_k(u)\ge tu$. This proves the conditional inequality in both cases. Unconditioning and averaging over $B$ gives \eqref{eq:pairslower}, because $Z$ is transitive and $\mathbb Ef_{Z,B}(h)=f_Z(g)$.

Combining the two bounds at the maximizer gives $(1-o(1))f_Z(g)^2\le3Df_X(g)^2$. Since $f_Z(g)=Df_X(g)$, this reads $(1-o(1))D^2\le3D$, so $D\le3+o(1)$.
\end{proof}

\subsection{Movement in quotient actions}

\begin{lemma}\label{lem:quot}
Let $\pi:G\twoheadrightarrow Q$, let $X$ be a transitive $G$-set on which $\ker\pi$ acts transitively and with $\ker(G\curvearrowright X)\subseteq\ker\pi$, and suppose $Q\ne1$ has no nontrivial abelian normal subgroup. Then $f_X(g)\ge\frac13$ whenever $\pi(g)\ne1$.
\end{lemma}

\begin{proof}
Let $m$ be the minimum of $f_X(g)$ over $g$ with $\pi(g)\ne1$, attained at $g$; then $m>0$. Some conjugate $h$ of $g$ has image not commuting with $\pi(g)$, since otherwise the conjugates of $\pi(g)$ would generate an abelian normal subgroup. For uniform $k\in\ker\pi$, $h_k=khk^{-1}$ has the same property, and $c=(h_kg)^{-1}gh_k$ satisfies $\pi(c)\ne1$, so $f_X(c)\ge m$. Since $\ker\pi$ is transitive, $h_k$ moves each point with probability $m$, independently of $g$, so the expected fraction in the intersection $I$ of the supports of $g$ and $h_k$ is $m^2$. As in Lemma~\ref{lem:pairs} the support of $c$ lies in $I\cup g^{-1}I\cup h_k^{-1}I$. So $m\le\mathbb Ef_X(c)\le3m^2$, whence $m\ge\frac13$.
\end{proof}

We use the following consequence of the classification of fixed point ratios. By Guralnick and Magaard \cite[Corollary~1]{GM}, see also \cite[Corollary~2.4]{BurSurvey}, every nonidentity element of a finite primitive group whose socle is not a product of alternating groups moves at least $3/7$ of the points; by Burness and Guralnick \cite[Corollary~2]{BG}, an element of prime order $r$ of a primitive group has fixed point ratio at most $1/\sqrt{r+1}$ unless the group lies between $\Alt(n)^t$ and $\Sym(n)\wr\Sym(t)$ in a product action on subsets. In particular every nonidentity element of an almost simple primitive group with nonalternating socle moves at least a third of the points.

\begin{lemma}\label{lem:almostsimple}
If $Q$ is almost simple with nonalternating socle $S$, then $f_X(g)\ge\frac13$ whenever $\pi(g)\ne1$, for every $X$ as in Lemma~\ref{lem:quot} except that $\ker\pi$ need not be transitive.
\end{lemma}

\begin{proof}
Put $Y=X/\ker\pi$. If $Y$ is a point, apply Lemma~\ref{lem:quot}. If $S$ acts nontrivially on $Y$, consider the $S$-orbits; none is trivial since $Q$ is transitive and $S$ normal. An orbit moved by $\pi(g)$ to another orbit contributes no fixed points. On a preserved orbit, the group generated by $S$ and $\pi(g)$ is almost simple and $S$ is transitive. Enlarge a point stabilizer to a maximal subgroup; it does not contain $S$, since together with $S$ it generates the group, so the primitive action on its cosets is faithful. The moved fraction can only decrease on passing to this coarser action, and the fixed point ratio bound above applies.

It remains that $S$ acts trivially on $Y$. For $y\in Y$ let $K_y$ be the kernel of the action of the setwise stabilizer $G_y$ on the fibre over $y$. The images $\pi(K_y)$ are normal in $Q_y\supseteq S$. If one contained $S$, all would, by conjugation; intersecting with $\pi^{-1}S$ and taking the iterated commutator inside $\pi^{-1}S$, where they are normal, would give a subgroup mapping onto $S$ and fixing $X$ pointwise, which is impossible. Hence every $\pi(K_y)$ meets $S$ trivially, so centralizes $S$, and is trivial. Each fibre therefore satisfies Lemma~\ref{lem:quot} for $G_y\twoheadrightarrow Q_y$, with $\ker\pi$ transitive on the fibre. Averaging over the fibres gives the claim.
\end{proof}

\begin{theorem}\label{thm:movement}
Suppose $Q$ has a unique minimal nontrivial normal subgroup $D=S_1\times\cdots\times S_b$ with nonabelian nonalternating simple factors, and let $X$ be as in Lemma~\ref{lem:almostsimple}. For $g\in G$ let $a(g)$ be the number of indices $i$ such that $\pi(g)$ does not centralize $S_i$; this includes every factor moved to a different factor. Then
\[
f_X(g)\ \ge\ \frac{a(g)}{3b} .
\]
\end{theorem}

\begin{proof}
The factors are permuted transitively, and $C_Q(D)=1$, since a normal subgroup meeting $D$ trivially is trivial. Put $Y=X/\ker\pi$ and $q=\pi(g)$.

Suppose first that $D$ acts nontrivially on $Y$. On a $D$-orbit $O$ call an index active if $S_i$ acts nontrivially on $O$; at least one is active, and an active factor moves every point of $O$, by normality in $D$. We claim that if an active index $i$ is affected by $q$, then $q$ moves at least a third of $O$. We may assume $qO=O$. If $q$ normalizes $S_i$, look at the $S_i$-orbits in $O$: on a preserved one, the image of $\langle S_i,q\rangle$ acts through an almost simple group in which $q$ is nontrivial, and Lemma~\ref{lem:almostsimple} applies; on the others all points move. If $qS_iq^{-1}=S_j$ with $j\ne i$, take an $S_i$-orbit $U$ containing a fixed point $y$ of $q$. Its fixed points lie in $U\cap S_jy$, and the $S_j$-orbits cut $U$ into pieces of equal size, since $S_i$ commutes with $S_j$ and is transitive on $U$. Unless $U=S_jy$, at most half the points of $U$ are fixed. In the equality case both groups act regularly on $U$; identifying $U$ with $S_i$ by $y\mapsto1$, $S_j$ acts as the right regular group, and $q$ acts by $x\mapsto\psi(x)^{-1}$ for an automorphism $\psi$ of $S_i$. If $T$ is the set of elements inverted by $\psi$ and $1\ne u\in T$, then $x,ux\in T$ forces $xu=ux$, so $2|T|-|S_i|\le|C_{S_i}(u)|\le|S_i|/5$, as a proper subgroup of a nonabelian simple group has index at least $5$. So the fixed fraction is at most $3/5$.

Now suppose $D$ acts trivially on $Y$. With $G_y,K_y$ as in the previous proof, call $i$ active at $y$ if $\pi(K_y)\cap S_i=1$; the intersection is either $1$ or $S_i$. If no index were active at some $y$, all $\pi(K_y)$ would contain $D$, and the commutator argument inside $\pi^{-1}D$ gives a contradiction. At $y$, the active factors are permuted by $Q_y$ and centralized by $\pi(K_y)$, because both are normal in $Q_y$ and their intersection lies in the product of the inactive factors. The image of $Q_y$ in the automorphisms of the active product contains all inner automorphisms, hence has no nontrivial abelian normal subgroup. The map from $G_y$ to this image factors through the action on the fibre, with transitive kernel containing $\ker\pi$. By Lemma~\ref{lem:quot}, an affected active factor costs at least a third of the fibre if it is preserved, and the whole fibre otherwise.

In either case choose a uniform orbit $O$, respectively a uniform $y$, and then a uniform active index. By conjugation transitivity the marginal on indices is uniform, and all parts have equal sizes. The probability of an affected active index is $a(g)/b$, which gives the bound.
\end{proof}

\section{The near-linear bound in normal closures}\label{sec:normal}

Throughout this section $N\ge1$ and $0\le\varepsilon<\kappa/3$ are fixed, and $\mathcal H$ is the compositum of the normal closures over $\Q$ of a family of number fields $K$ with $E_K(N)\le\varepsilon$. Put
\[
\mathcal E(n)=(\log n)^{6/7}(\log\log n)^{2/3}\qquad(n\ge3).
\]

\begin{theorem}\label{thm:normal}
Assume \cite[Theorem~2.1]{OAI}. For $x\in\Qbar^\times$ of infinite order put $n=n(x)$ and $r=[\mathcal H(x):\mathcal H]$. For $n$ sufficiently large in terms of $N$ and $\varepsilon$,
\begin{equation}\label{eq:nearlinear}
\log M(x)\ \ge\ \frac nr\exp\big(-\mathcal E(n)\big).
\end{equation}
The threshold for $n$ is independent of $r$ and of the family; and $r$ may be replaced by $[\mathcal H(x^j):\mathcal H]$ for any $j$ with $d(x^j)=n$. In particular, for every $\delta>0$ there is $c(N,\varepsilon,\delta)>0$ with
\begin{equation}\label{eq:nearlinear2}
r\log M(x)\ \ge\ c(N,\varepsilon,\delta)\,n^{1-\delta}\qquad\text{for all }x .
\end{equation}
\end{theorem}

For $x\in \mathcal H$ this gives $\log M(x)\ge n^{1-o(1)}$. More generally $r\le n^\vartheta$ gives the exponent $1-\vartheta-o(1)$. This is not yet a uniform lower bound for $h(x)$, and by Theorem~E none holds in general.

\subsection{Outline}
We start from Chen's norm descent (Lemma~\ref{lem:normdescent}), which reduces to a power-stable $\beta$ of degree $n$ with $h(\beta)=m(x)/n$. Assume $h(\beta)$ is very small. First, the product theorem of Amoroso and Viada shows that independent tuples of conjugates have huge Galois orbits; after combining small blocks, this forces a minimal normal subgroup of the Galois image which is a product of large alternating groups (Proposition~\ref{prop:alternating}). Second, from a $p$-cycle in such an alternating factor we construct a short nontorsion quotient of conjugates $z$ of small height, of bounded degree over a field $K_J$ that is the fixed field of an ordered-pair stabilizer (Proposition~\ref{prop:shortproduct}). The truncated different of $K_J$ is controlled by that of one input field through Lemmas~\ref{lem:compare} and~\ref{lem:pairs}, and Corollary~\ref{cor:relative} then bounds $h(z)$ from below, a contradiction.

\subsection{Notation}
By Lemma~\ref{lem:normdescent} let $\beta$ be power-stable of degree $n$ with $h(\beta)=m(x)/n$ and $[\mathcal H(\beta):\mathcal H]\le r$. Let $G$ be the Galois group of the splitting field of $\beta$ and $X_0$ the set of its $n$ conjugates. For $b\in\Qbar^\times$ write $[b]$ for its class in $\Qbar^\times\otimes_\Z\Q$, written additively. The classes of the elements of $X_0$ are distinct, since equal classes would give a torsion quotient of two conjugates, hence a collision of conjugates of a power. A tuple is \emph{independent} if its classes are linearly independent. Put
\[
\lambda=\log n,\qquad\ell=\log \lambda,\qquad s=\frac{\lambda^{1/7}}{\ell^{2/3}},\qquad U=\frac \lambda s=\mathcal E(n),\qquad h=h(\beta).
\]
Until the final step all estimates are absolute for sufficiently large $n$. We assume
\begin{equation}\label{eq:smallh}
h\le e^{-U}.
\end{equation}

\begin{lemma}\label{lem:AV}
For every fixed $C_0$ and $1\le t\le C_0s^2\ell$, every independent tuple of $t$ elements, each a conjugate of $\beta$ or a quotient of two conjugates, has a $G$-orbit of cardinality $D$ with
\begin{equation}\label{eq:AV}
\log D\ \ge\ t\big(\log(1/h)-o(U)\big)\ \ge\ \frac{tU}2 .
\end{equation}
Moreover, a transitive orbit of $b$ distinct nonzero classes whose span has dimension $a$ satisfies $b\le3^{a^2}$, and its vectors can be realized, preserving linear relations, as unit vectors in $\R^a$ with mean outer product $I_a/a$, on which the group acts orthogonally.
\end{lemma}

\begin{proof}
The field generated by the tuple has degree $D\le n^{2t}$, and its entries have height at most $2h$. The product estimate of Amoroso and Viada \cite[Corollary~1.6]{AV} gives
\[
(2h)^t\ \ge\ D^{-1}\big(1050\,t^5\log(3D)\big)^{-t^2(t+1)^2}.
\]
The loss per coordinate in the logarithm is $O(t^3\ell)=O(s^6\ell^4)=O(\lambda^{6/7})=o(U)$, uniformly in the stated range. With \eqref{eq:smallh} this gives \eqref{eq:AV}.

For the second part, the finite group acting on the lattice generated by the orbit embeds into $GL_a(\F_3)$ by reduction: a nonidentity kernel element of prime order $\ell'$ would have the form $I+3^uA$ with $u\ge1$ and $A\not\equiv0\pmod3$, and in the binomial expansion of its $\ell'$-th power the linear term has strictly smaller $3$-adic order than all higher terms, also for $\ell'=3$. So $b\le|GL_a(\F_3)|\le3^{a^2}$. For the realization, project the standard basis of $\R^b$ onto the orthogonal complement of the space of relations. The projection is equivariant, its columns have common squared norm $a/b$, and their outer products sum to the identity on the image; rescale by $\sqrt{b/a}$.
\end{proof}

\subsection{Combining small blocks}

\begin{lemma}\label{lem:fibers}
There is a $G$-invariant partition of $X_0$ into fibres of size $B=\exp(O(s^2))$ such that, on the set $Y$ of fibres, every orbit of a point stabilizer away from its fixed point has size at least
\[
\Delta=\exp\big(\lambda/(1000s^2)\big).
\]
\end{lemma}

\begin{proof}
Choose an invariant partition of maximal fibre size $B\le\exp(U/4)$, and put $t=\lceil8s\rceil$. Any equivariantly defined family of subsets indexed by $Y$, each of cardinality at most $\exp(U/4)$, has span of dimension less than $t$ in each subset: otherwise $t$ independent entries in one subset would have at most $n\exp(tU/4)$ images, contradicting \eqref{eq:AV}. Applied to the fibres themselves, and by transitivity of their stabilizers, this gives $B\le3^{t^2}$ by Lemma~\ref{lem:AV}.

Suppose a pair of distinct points of $Y$ gives a suborbit of size $d_0<\Delta$. Form the undirected graph of this orbital and its reverse; the reverse subdegree is the same by counting edges, so the valency is at most $2d_0$. The connected components give a strictly coarser invariant partition, whose lifted fibres have size greater than $\exp(U/4)$ by maximality. But every ball of radius $t$ lifts to at most $B(1+2d_0)^t\le\exp(U/4)$ original points. The ranks of the lifted balls of radii $0,\dots,t$ depend only on the radius, are positive and less than $t$, so two consecutive ranks agree. For adjacent centres the smaller ball at either centre is contained in the larger ball at the other, and equality of dimensions identifies the spans throughout each component. Its lift therefore has rank less than $t$, hence size at most $3^{t^2}$ by transitivity of the component stabilizer, contradicting maximality.
\end{proof}

Let $Q$ be the image of $G$ on $Y$, $\pi:G\to Q$, and $\Pi=\ker\pi$. Choose a minimal nontrivial normal subgroup $D\trianglelefteq Q$. Recall that a minimal normal subgroup is either elementary abelian or a direct product of isomorphic nonabelian simple groups permuted transitively by conjugation. Call a simple factor \emph{active} on a $D$-orbit if it acts nontrivially there; being normal in $D$, it then moves every point of that orbit.

There are at most $n$ factors in total: choosing a subgroup of one fixed prime order in each factor gives an elementary abelian subgroup of rank equal to the number of factors, and in its faithful action the codimensions of the kernels on the separate orbits add up to at least the rank, each bounded by the corresponding orbit size. There are at most $2\log_2n$ active factors on any one $D$-orbit. Indeed, choose a minimal collection of active factors whose product is transitive there; adding its members one at a time at least doubles the orbit, since a factor not enlarging the current orbit would preserve it and could be discarded. The remaining active factors commute with this transitive group; their product acts faithfully, as a normal subgroup of a product of nonabelian simple groups is a product of factors, and freely, so its order is at most the orbit size.

In the nonabelian case some simple factor $S$ has an orbit $Y_0$ of size at least $\Delta/(2\log_2n)$: take a pair $y,gy$ with $g$ in an active factor; the $Q_y$-orbit of $gy$ has size at least $\Delta$ by Lemma~\ref{lem:fibers} and lies in the union of the orbits of the active factors at $y$. In the abelian case put $S=D$ and let $Y_0$ be any $D$-orbit; its size is at least $\Delta$, since the orbit partition is invariant and the action faithful.

\begin{proposition}\label{prop:alternating}
Under \eqref{eq:smallh}, $D$ is a product of alternating groups.
\end{proposition}

\begin{proof}
Suppose first that $S$ is nonabelian and not alternating. We use two results. By Chen's class estimate \cite[(5.5)]{OAI2}, there is $u\ne1$ in $S$ with $|u^Q|\le n^{514}$; here the action is faithful of degree at most $n$ with at most $n$ conjugate factors. By Guralnick and Tiep \cite[Proposition~2.22(i)]{GT}, $|\chi(u)|/\chi(1)\le19/20$ for every nontrivial irreducible character $\chi$ of $S$. In the abelian case we use uniform averaging instead.

Put $P=\pi^{-1}S$ and choose a $P$-orbit $X_1\subseteq X_0$ over $Y_0$. It maps onto $Y_0$, so the dimension $a$ of its span satisfies $a\gg\sqrt \lambda/s$ by Lemma~\ref{lem:AV}. Use the orthogonal realization of Lemma~\ref{lem:AV}, with unit vectors $v_x$, and put
\[
l=\lceil32s\rceil,\qquad m_0=\lceil10^8s\ell\rceil,\qquad q=\lceil1000\ell\rceil .
\]
Take $m_0$ independent uniform samples $x_i\in X_1$ and $l$ independent random elements $g_j\in P$, independent of the samples, and form the array $(g_jx_i)_{i,j}$. If $S$ is abelian, choose $g_j$ uniformly. Otherwise let $g_j$ be a product of $q$ independent uniform lifts, through full fibres of $\pi$, of uniform $S$-conjugates of $u$.

Let $T_x=v_xv_x^t$ in the space of matrices with the Hilbert--Schmidt norm. In the nonabelian case
\[
\big\|\mathbb E_{g_j}T_{g_jx}-I_a/a\big\|\le(19/20)^q .
\]
Indeed, on the matrix space with its orthogonal conjugation action, the average over one lift first projects onto the $\Pi$-invariants; there the action factors through $S$, and the central class average acts by $\chi(u)/\chi(1)$ on each complex irreducible constituent by Schur's lemma. The invariant projection of $T_x$ is the full orbit average $I_a/a$, and the $q$-th power gives the assertion. In the abelian case the error is zero.

For two positions in the same row and different columns, the expected squared inner product is at most $1/a+(19/20)^{2q}$, by conditioning on $x_i$. For two different rows it is $1/a$, by conditioning on the transformations. So for $t=m_0l=o(a)$ the expected trace of the square of the Gram matrix is at most $t+t^2(1/a+(19/20)^{2q})=t+o(t)$, while its trace is $t$. By Cauchy's inequality on its eigenvalues, some realization of the array has rank at least $t/2$.

Under the full group the images of the seeds have at most $n^{m_0}$ choices. In the nonabelian case the conjugates of the projected transformations have at most $n^{514lq}$ choices together, and they determine all projected array entries; in the abelian case one additional projected entry per column suffices, since $S=D$ is normal and abelian and the image of one point determines a translation of its orbit. Lifting all entries costs at most $B^t$. So the logarithm of the orbit size of the array is at most
\[
(m_0+514lq)\lambda+t\log B\le2m_0\lambda .
\]
An independent subtuple of size $t/2$ has logarithmic orbit size at least $tU/4\ge8m_0\lambda$ by \eqref{eq:AV}, a contradiction.
\end{proof}

\subsection{The alternating case}
By Proposition~\ref{prop:alternating}, $D=\prod_iS_i$ with each $S_i\cong\Alt(k)$, and the factor $S$ with the large orbit $Y_0$ shows $k\to\infty$; also $k\le n$ by comparing orders in the faithful action. Identify the factors with alternating groups on disjoint sets of $k$ letters. Conjugation by $Q$ acts on their union $\Lambda$: the transporting bijections are unique, since all automorphisms of $\Alt(k)$ are induced by permutations and the centralizer in $\Sym(k)$ is trivial for $k\ge7$. This action is transitive, contains the product of the alternating groups, and has kernel $C_Q(D)$.

\begin{lemma}\label{lem:exceptional}
One has $k\ge\exp(\lambda/(5000s^2))$. For $y\in Y$ moved by $S$ there is a canonical nonempty set $E_y$ of at most $d_0=\lceil20000s^2\rceil$ letters in its block with
\[
\Alt(E_y^c)\le S_y\le\Stab_S(E_y),
\]
the complement taken in the block and the stabilizer setwise. These sets transport equivariantly. Moreover
\begin{equation}\label{eq:logk}
\log k\ \ge\ \log(1/h)-U .
\end{equation}
\end{lemma}

\begin{proof}
A $3$-cycle moves some $y$, and the suborbit of its image under $Q_y$ has size at most $(2\log_2n)k^3$, since the conjugates of that cycle lie in active factors there and transport as $3$-cycles. Lemma~\ref{lem:fibers} gives the lower bound for $k$. Now $d_0=o(k)$ and $\binom k{d_0}\ge(k/d_0)^{d_0}>n$. The small-index theorem for alternating groups \cite[Theorem~5.2A]{DM}, applied to $[S:S_y]\le n$, gives a set of fewer than $d_0$ exceptional letters off which the full alternating group lies in $S_y$; the exceptions of middle size and bounded degree do not occur as $k\to\infty$ and $d_0/k\to0$. The largest such alternating support is unique, since two candidate supports overlap in at least two letters and generate the alternating group on their union, by $3$-cycles with two fixed common letters. Take $E_y$ to be the complement of the largest support. This gives equivariance and both inclusions. In particular the image of $y$ under an element of $S$ is determined by its values on $E_y$.

For \eqref{eq:logk}, fix $a\in E_y$ and let $S'$ be the alternating group fixing $E_y\setminus\{a\}$ pointwise. Its orbit on $y$ has exactly $k-|E_y|+1$ points, indexed by the replacements for $a$, and distinct replacements give distinct exceptional sets. An orbit above it under $\pi^{-1}(S')$ has rank $\gg\sqrt \lambda/s$ by Lemma~\ref{lem:AV}; choose $t=\lceil8s\rceil$ independent conjugates there. Their images under $G$ admit at most $n^2k^{t+1}B^t$ choices: record the new factor, the image of $y$, the marked letter and the $t$ replacements, and finally the actual entries in their fibres. By \eqref{eq:AV}, $t(\log(1/h)-o(U))\le2\lambda+(t+1)\log k+t\log B$. Since $\log k\le \lambda$, the loss is at most $3\lambda/t+o(U)<U$.
\end{proof}

For the rest of the section fix $y$ and $a$ as above. Put $P=[\pi^{-1}S,\pi^{-1}S]$; it maps onto $S$ and fixes all roots of unity of the splitting field, since their Galois action is abelian. Choose a prime $p$ with $\max(2,B)<p\le2\max(2,B)$, by Bertrand's postulate; so $p=\exp(O(s^2))$. Take a $p$-cycle in $S$ meeting $E_y$ only in $a$ and sending $a$ to a letter $b$. It has a lift $\tau\in P$ of order $p$: the kernel $\Pi\hookrightarrow\prod_Y\Sym(B)$ has order prime to $p$, so a suitable power of any lift has order $p$ and the prescribed projection. Every element of order $p$ fixes pointwise every fibre it preserves, because $p>B$. Put
\[
\beta_0\in X_0\ \text{above}\ y,\qquad\gamma=\tau(\beta_0)/\beta_0 .
\]
Since $\pi(\tau)y\ne y$ and $\beta$ is power-stable, $\gamma$ has infinite order. Let $J\subseteq J_+$ be the stabilizers in $G$ of the ordered pair $(a,b)$ and of the unordered pair $\{a,b\}$.

\begin{lemma}\label{lem:Jorbit}
For $t=\lceil16s\rceil$ the span of the $J$-orbit of $[\gamma]$ has dimension less than $2t$. Consequently $M_0=|J_+[\gamma]|\le2\cdot3^{4t^2}$.
\end{lemma}

\begin{proof}
Suppose the rank is at least $2t$. For independent uniform $h_1,\dots,h_t\in J$, the classes $h_j[\gamma]$ are independent with probability at least $2^{-t}$: in the realization of Lemma~\ref{lem:AV}, the probability of lying in a fixed subspace of dimension $i$ is at most the mean squared length of the projection onto it, which is at most $i/(2t)$; apply this conditionally at each step.

Let $C_j$ be the support of the projected cycle of $h_j\tau h_j^{-1}$ on letters, and $A_j=h_j(E_y\setminus\{a\})$; the sets $A_j$ omit $a$ and $b$. We may also require that $C=\bigcup_jC_j$ is disjoint from $A=\bigcup_jA_j$: for equal indices this is automatic, and for different indices the sets are independent and the image of $J$ contains the alternating group on the $k-2$ remaining letters, so the failure probability is at most $t^2pd_0/(k-2)=o(2^{-t})$ by Lemma~\ref{lem:exceptional}. Fix such a realization.

Choose $u_1,\dots,u_t\in P$ whose projected permutations fix $A$ pointwise and send $C$ to pairwise disjoint sets off $A$; this is possible since $t^2p+td_0+2<k$, which leaves letters for parity correction. Consider the $t^2$ classes $u_ih_j[\gamma]$. Each row $i$ is independent. Let $P_i$ be the group generated by $u_ih_j\tau h_j^{-1}u_i^{-1}$, $1\le j\le t$. Its averaging operator annihilates all differences in row $i$, each of which is a generator minus the identity applied to a vector, and fixes every conjugate used in every other row: the exceptional sets there are the $A_j$ with one of $u_{i'}a,u_{i'}b$ adjoined, disjoint from $u_iC$ for $i'\ne i$, so each generator preserves the relevant fibres and fixes them pointwise by its order. Subtracting the averaging operator from the identity isolates row $i$ in any relation, so all $t^2$ classes are independent.

The tuple of actual quotients has at most $n^{t+1}k^{2t+1}B^{2t^2}$ images: record the new factor, the $t$ images of $h_jy$ in $Y$, the image of $a$, and the $2t$ images of the replacement letters $u_ia,u_ib$; by Lemma~\ref{lem:exceptional} these determine all projected numerators and denominators, since each replacement fixes the other exceptional letters pointwise; there are at most $B$ choices for each lift. The logarithm of this count is at most $(3t+2)\lambda+2t^2\log B<t^2U/2$, contrary to \eqref{eq:AV}. The orbit bound follows from Lemma~\ref{lem:AV} and $[J_+:J]\le2$.
\end{proof}

\begin{proposition}\label{prop:shortproduct}
There is an element $z$ of the splitting field, of infinite order, of the form
\[
z=g(\gamma)/\gamma,\qquad g\in P\cap J_+,\qquad h(z)\le4h,\qquad|Jz|\le2M_0^2B^2 .
\]
\end{proposition}

\begin{proof}
Put $V=P\cap J_+$ and $\Pi_0=P\cap \Pi$. The group $V$ is normal in $J_+$, since $J_+$ normalizes the factor $S$ and hence $P$, and it projects onto the unordered pair stabilizer in $S$. We first show that $V$ moves $[\gamma]$. The preimage in $P$ of $\Alt(E_y^c)$ preserves each $\Pi_0$-orbit in the fibre above $y$: it acts on at most $B$ such orbits through the simple group $\Alt(k-|E_y|)$, whose order exceeds $B!$. Choose distinct $c,d$ outside $E_y\cup\{b\}$ and a lift $v\in V$ of $(a\,b)(c\,d)$. Both $\tau^{-1}v$ and $v\tau$ project to permutations fixing $E_y$ pointwise, so $v$ exchanges the $\Pi_0$-orbits of $\beta_0$ and $\tau\beta_0$, as $\Pi_0$ is normal in $P$. If $V$ fixed $[\gamma]$, averaging over $\Pi_0$ would leave it unchanged, but $v$ negates this average by the exchange, which is impossible for a nonzero class. Take $g\in V$ moving $[\gamma]$; then $z$ has infinite order and $h(z)\le2h(\gamma)\le4h$.

For $w=j\gamma$ with $j\in J_+$, let $V_{[w]}$ be the stabilizer of its class; its index in $V$ is at most $M_0$. The image of $V_{[w]}$ in $S$ contains $\Alt(k-2)$ on the remaining letters, since the action of this simple group on the cosets of the image is trivial by order, as $M_0<k-2$ for large $n$. This alternating group is perfect and has index at most two in the unordered pair stabilizer, so the image has abelianization of order at most two. Because $V$ fixes the roots of unity, $\sigma\mapsto\sigma(w)/w$ is a homomorphism on $V_{[w]}$ to a finite cyclic group. Its image on $V_{[w]}\cap \Pi$ has order at most $B^2$: a lift of a generator of that image acts on the two entries defining $w$ within their fibres, so a power of exponent at most $B^2$ fixes both. The full image therefore has order at most $2B^2$, and $|Vw|\le2M_0B^2$.

Choose one representative $w$ in each class of $J_+[\gamma]$. For $j\in J_+$ the value $jz$ equals $(jgj^{-1})(w)/w$ for the representative of $j[\gamma]$, the torsion multiplier cancelling because $jgj^{-1}\in V$. This gives at most $2M_0^2B^2$ possibilities.
\end{proof}

\subsection{Proof of Theorem~\ref{thm:normal}}
Put $r_0=[\mathcal H(\beta):\mathcal H]\le r$. If \eqref{eq:smallh} fails, then $m(x)=nh>ne^{-U}\ge(n/r)e^{-U}$ and we are done. Otherwise we use the letter action of the previous subsection. Choose a finite compositum $F_0$ of input normal closures containing the coefficients of the minimal polynomial of $\beta$ over $\mathcal H$ (adjoin $\Q$ as an input if necessary). Let $M$ be its compositum with the splitting field of $\beta$, $\mathcal G=\Gal(M/\Q)$; all previous actions pull back along $\mathcal G\twoheadrightarrow G$. The normal subgroup $N_0=\Gal(M/F_0)$ has orbit of size exactly $r_0$ on $\beta$, since the minimal polynomial remains irreducible over $F_0$.

If $N_0$ acts nontrivially on $\Lambda$, its image in $Q$ does not centralize $D$, so its commutator with $D$ is $D$ by minimality, and its image contains $D$. The orbits of $D$ on $Y$ all have the same size, at least $k$, since an active alternating factor has no nontrivial orbit of smaller size. So $r_0\ge k$, and \eqref{eq:logk} gives $r_0h\ge e^{-U}$, as required.

Otherwise let $N_1,\dots,N_m$ be the kernels of the embedding actions of the inputs chosen for $F_0$; their intersection is $N_0$. In the image on $\Lambda$, every nontrivial normal subgroup contains the image of $D$, which is minimal normal with trivial centralizer there by its independent natural actions. By Lemma~\ref{lem:select} some input $K$ has embedding kernel acting trivially on $\Lambda$. Let $K_J\subseteq M$ be the fixed field of the preimage of $J$. Its embedding set is the ordered-pair action of Lemma~\ref{lem:pairs}, so Lemmas~\ref{lem:pairs} and~\ref{lem:compare} give
\[
E_{K_J}(N^2)\le(3+o(1))\varepsilon\le\theta:=\frac{3\varepsilon+\kappa}2<\kappa
\]
for $n$ large. By Proposition~\ref{prop:shortproduct}, $[K_J(z):K_J]\le2M_0^2B^2=\exp(O(s^2))$ and $h(z)\le4h$. Corollary~\ref{cor:relative} gives
\[
4e^{-U}\ \ge\ h(z)\ \gg_{N,\varepsilon}\ \exp(-O(s^2)),
\]
which is impossible since $s^2=o(U)$. This excludes the second case. Multiplying by $n$ and using Lemma~\ref{lem:normdescent} proves \eqref{eq:nearlinear} with the asserted uniform threshold. Since $\mathcal E(n)=o(\log n)$, \eqref{eq:nearlinear2} follows for large $n$; in any bounded range of $n$, Northcott's theorem applied to $\beta$ gives a positive minimum of $h(\beta)$ among the values at most one, if any occur.\qed

\begin{corollary}\label{cor:normalbrd}
Theorem~\ref{thm:normal} holds for the normal closure of a compositum of finitely many algebraic extensions of bounded root discriminant, with a threshold depending on those extensions. For bounded $r$ and bounded $m(x)$, only finitely many power-stable $\beta$ occur in Lemma~\ref{lem:normdescent}.
\end{corollary}

\begin{proof}
For each extension take a finite subfield $F$ with $D_F$ within $\kappa/100$ of the supremum, and one integer $N$ with $\nu_v(N)\ge S_v(F)$ for all these $F$, possible by finite support. Every larger finite subfield $K$ of the same extension has $E_K(N)\le D_K-D_F\le\kappa/100$ by Lemma~\ref{lem:EL}, and these fields exhaust the extensions. The finiteness follows from \eqref{eq:nearlinear2} and Northcott's theorem. This choice of $N$ need not be effective from the value of the supremum alone.
\end{proof}

\section{A counterexample for normal closures}\label{sec:counter}

In this section we prove Theorem~E. Thus bounded root discriminant and the Bogomolov property need not survive normal closure. The radicals involved have $n(x)=1$ and $m(x)=\log3$, so they do not contradict Theorem~\ref{thm:normal}; and for $\varepsilon=0$ Corollary~\ref{cor:eps0} gives a relative height gap. The idea is to let each layer ramify at only a small fraction of the places above $3$, while its conjugates together account for the full local extension.

\begin{lemma}\label{lem:covering}
For an integer $c\ge1$ and $0<\rho<1$, every sufficiently large finite group $\Gamma$ has a subset $U$ with $|U|\le\rho|\Gamma|$ such that every subset of at most $c$ elements lies in some left translate of $U$.
\end{lemma}

\begin{proof}
Include each element of $\Gamma$ in $U$ independently with probability $\rho/2$. For a fixed $c$-element set $A$, a greedy choice gives at least $|\Gamma|/c^2$ pairwise disjoint left translates of $A$, since each choice excludes at most $c^2$ translates. The probability that no translate of $A$ lies in $U$ is therefore at most $\exp(-|\Gamma|(\rho/2)^c/c^2)$. Summing over at most $|\Gamma|^c$ sets $A$, and using Markov's inequality for the event $|U|>\rho|\Gamma|$, of probability at most $\frac12$, the total failure probability is less than one for large $|\Gamma|$. Smaller sets can be enlarged to size $c$.
\end{proof}

\begin{lemma}\label{lem:retraction}
Let a profinite group $\mathcal N$ be topologically generated by subgroups grouped into finitely many cells indexed by a set $I$. Suppose that for each $B\subseteq I$ there is a continuous retraction $e_B$ of $\mathcal N$ fixing the subgroups in the cells of $B$ pointwise and killing all others. Let $\phi$ be a continuous homomorphism onto a finite nilpotent group of class at most $c$. Then
\[
\bigcap_{|B|\le c}\ker(\phi\circ e_B)\subseteq\ker\phi .
\]
\end{lemma}

\begin{proof}
The retractions compose by intersection, $e_Be_{B'}=e_{B\cap B'}$, as one checks on generators. Map $\mathcal N$ to the product of the groups $\phi e_B(\mathcal N)$ over all $B$ and call the image $W$; it is finite nilpotent of class at most $c$, and every retraction descends to $W$ because the common kernel is stable. Let $W_i$ be the lower central series of $W$. On $W_i/W_{i+1}$, written additively, let $\delta_j$ delete cell $j$, that is, act by $e_{I\setminus\{j\}}$. These are commuting idempotents, and their simultaneous projections
\[
P_A=\prod_{j\in A}(1-\delta_j)\prod_{j\notin A}\delta_j\qquad(A\subseteq I)
\]
sum to the identity, without division. The quotient $W_i/W_{i+1}$ is generated by iterated commutators of weight $i$ of elements of the generating subgroups, by the elementary commutator identities modulo $W_{i+1}$. Each uses at most $i$ cells, so $P_A$ kills it when $|A|>i$, because some deletion in $A$ fixes it. For $|A|\le i$, $P_A$ factors through $e_A$. Now the image in $W$ of an element of the displayed intersection is killed by every $e_A$ with $|A|\le c$, since its coordinates after retraction are $\phi e_{A\cap B}$. Induction on $i$ puts the image in $W_{c+1}=1$. Taking the coordinate $B=I$ proves the claim.
\end{proof}

\subsection{The ambient extension}
Choose twenty distinct primes $q_i\equiv1\pmod9$ and put
\[
K=\Q\Big(\zeta_3,\Big(\prod_iq_i\Big)^{1/3}\Big),\qquad S=\{v:\ v\mid3\ \text{in}\ K\}.
\]
The field $K$ has degree six and signature $(0,3)$. Each $q_i$ is a cube in $\Q_3$, since $q_i\in1+9\Z_3=(1+3\Z_3)^3$, the $3$-adic logarithm identifying cubing on $1+3\Z_3$ with multiplication by $3$ on $3\Z_3$. Thus $|S|=3$ and $K_v=\Q_3(\zeta_3)$ for $v\in S$, a tame quadratic extension of $\Q_3$. Elsewhere $K$ is tame and unramified outside the $q_i$.

The maximal unramified pro-$3$ extension of $K$ in which the places of $S$ split completely is infinite. Indeed, adjoining all $q_i^{1/3}$ gives over $\Q(\zeta_3)$ a Kummer extension of rank $20$, by the separate valuations, hence of rank $19$ over $K$. It splits completely at $S$, because every $q_i$ is a cube in $\Q_3$. At $q_i$ the tame inertia in this elementary abelian extension over $\Q(\zeta_3)$ is cyclic of order at most three and already exhausted by $K$, and all other places are unramified over $K$. So the generator rank of the Galois group of the full unramified, $S$-split pro-$3$ tower satisfies $d\ge19$, while its relation rank satisfies $r-d\le r_1+r_2-1+\delta+|S|=0+3-1+1+3=6$ by the Shafarevich--Koch bound with split places \cite{HM,NSW}. This contradicts the Golod--Shafarevich inequality $r>d^2/4$ for a finite nontrivial pro-$3$ group \cite{GS}.

For sets $U,V$ of places write $K^V_U(3)$ for the maximal pro-$3$ extension of $K$ unramified outside $U$ in which all places of $V$ split completely. By Schmidt's theorem \cite{Schmidt} for the prime $3$, the set $S$ above, and empty auxiliary sets, there is a finite set $S_0$ of places disjoint from $S$ such that
\[
\mathcal A=K^S_{S_0}(3),\qquad \mathcal M=K_{S\cup S_0}(3),\qquad\mathcal N=\Gal(\mathcal M/\mathcal A)\cong\mathop{\ast}_{w\in S(\mathcal A)}\Gal(K_v(3)/K_v),
\]
a free pro-$3$ product of the decomposition groups $\mathcal D_w$, for chosen prolongations $w$ with $v=w|_K$, indexed by the profinite space $S(\mathcal A)$ of places of $\mathcal A$ above $S$. The group $\Gamma=\Gal(\mathcal A/K)$ is infinite by the preceding paragraph. Since $S$ splits completely in $\mathcal A$, choosing origins identifies $S(\mathcal A)$ with $|S|$ copies of the left $\Gamma$-space $\Gamma$. In this free product of a bundle, every clopen subset $V$ of the index space gives a continuous retraction $e_V$ retaining the factors indexed by $V$ and killing the others: the inclusion of the bundle on $V$ and the constant identity off $V$ form a continuous fibrewise homomorphism by clopenness, and the universal property applies.

\subsection{The smaller field}
Exhaust $\mathcal M$ by an increasing sequence of finite Galois extensions $L_j/K$, and let $\phi_j$ be the restriction of $\mathcal N$ to $L_j$, with codomain its image, a finite $3$-group of nilpotency class at most $c_j\ge1$. Put
\[
a_j=\big(1+\log_3[L_j:K]\big)\log3,\qquad\rho_j=\min\big(\tfrac12,\ \tau2^{-j}/a_j\big)\qquad(j\ge1).
\]
Every local absolute different of $L_j$ above $3$ has normalized valuation at most $a_j$, by Lemma~\ref{lem:tame}(b) and the tameness of $K_v/\Q_3$. Choose a finite quotient $\Gamma_j$ of $\Gamma$ large enough to apply Lemma~\ref{lem:covering} with $c_j$ and $\rho_j$, possible as $\Gamma$ is infinite. Use that subset on every copy of $\Gamma_j$, and let $U_j\subseteq S(\mathcal A)$ be its inverse image. A \emph{cell} is the inverse image of one element of $\Gamma_j$ across all copies; every union of at most $c_j$ cells lies in a translate of $U_j$.

For clopen $V\subseteq S(\mathcal A)$ let $\mathcal C(j,V)$ be the fixed field in $\mathcal M$ of the closed normal subgroup of $\mathcal N$ generated by
\[
\mathcal D_w\ (w\notin V),\qquad\mathcal D_w\cap\ker\phi_j\ (w\in V).
\]
Then $\mathcal A\subseteq \mathcal C(j,V)$ and $\mathcal C(j,V)/\mathcal A$ is Galois. The definition does not depend on the prolongations, by normality and since $L_j/K$ is Galois, and an automorphism over $K$ with image $\sigma\in\Gamma$ sends $\mathcal C(j,V)$ to $\mathcal C(j,\sigma V)$. Put
\[
\mathcal C=\prod_{j\ge1}\mathcal C(j,U_j)\ \ (\text{compositum}),\qquad N_*=\prod_pp ,
\]
the product over the primes below $S\cup S_0$ and the $q_i$.

\begin{lemma}\label{lem:counterE}
Every finite subfield $F$ of $\mathcal C$ satisfies $E_F(N_*)\le\tau$.
\end{lemma}

\begin{proof}
Take finitely many indices whose compositum contains $F$, and adjoin $K$ and the finite layer of $\mathcal A/K$ corresponding to the intersection of the chosen quotient kernels; by Lemma~\ref{lem:EL} this can only increase $E_F(N_*)$. Outside $3$ every layer is tame, since $\mathcal M/K$ is pro-$3$ and the base is tame, so $N_*$ removes all these terms. At a place above $3$, the local field contributed by $\mathcal C(j,U_j)$ over the split base is trivial off $U_j$, and on $U_j$ it is contained in the corresponding local field of $L_j$: the decomposition group there is the full local pro-$3$ group, and the defining subgroup contains its kernel on $L_j$ when active, or the whole decomposition group when inactive. Since the $L_j$ are nested, at a common prolongation the compositum is locally contained in the largest active $L_j$, or in $K_v$ if none is active. So the excess over $\log3$ is at most $\sum_ja_j\mathbf 1_{U_j}$ over the selected indices. Over each $v\in S$ the layer resolving the colourings splits completely, giving uniform weights on each finite quotient, and the weights above each place add up to its weight. Hence the total is at most $\sum_ja_j\rho_j\le\tau$.
\end{proof}

\begin{proof}[Proof of Theorem~E]
Let $\mathcal C'$ be the compositum of all $K$-conjugates of $\mathcal C$. We show $\mathcal C'=\mathcal M$. Let $\sigma\in\Gal(\mathcal M/\mathcal C')$ and fix $j$. For any union $V$ of at most $c_j$ cells choose a translate $U$ of $U_j$ containing $V$. Then $\sigma$ fixes $\mathcal C(j,U)$, and $\phi_je_V$ kills the defining subgroup of $\mathcal C(j,U)$: on a retained factor it is $\phi_j$, restricted to $\ker\phi_j$, and on every other factor it is trivial. So $\phi_je_V(\sigma)=1$. Lemma~\ref{lem:retraction} for this finite partition gives $\phi_j(\sigma)=1$. This holds for all $j$, so $\sigma=1$, and the normal closure of $\mathcal C$ over $\Q$ contains $\mathcal M$.

The splitting field of $X^{3^j}-3$ over $K$ is a $3$-extension, since $K$ contains $\mu_3$ and adjoining $\mu_{3^j}$ and then a root has $3$-power degree; it is unramified outside $S$ by the polynomial discriminant. So $3^{1/3^j}\in \mathcal M$; these numbers have $d=3^j$ by Eisenstein's criterion, $h=3^{-j}\log3$ and $n=1$. For units, Dirichlet's unit theorem gives a nontorsion unit $u$ of $K$, as $K$ has signature $(0,3)$. The splitting field of $X^{3^j}-u$ over $K$ is again a $3$-extension, unramified at every finite place away from $3$ since $u$ is a unit and the discriminant is a unit there. So $u^{1/3^j}\in \mathcal M$, with $h(u^{1/3^j})=3^{-j}h(u)>0$. Finally $D_F\le\log N_*+E_F(N_*)$ by summing the normalized integer valuations, and $\mathcal C$ is unramified outside the primes dividing $N_*$. The auxiliary set $S_0$ and $N_*$ do not depend on $\tau$.
\end{proof}

\section{A height gap for Galois generators}\label{sec:galois}

We prove Theorem~G by locating a short product of conjugates in the compositum of at most three conjugate fields.

\begin{lemma}\label{lem:galoisdescent}
Let $L=\Q(x)$ be Galois with group $G$, $e=|\mu(L)|$, $F=\Q(x^e)$ and $P=\Gal(L/F)$. If $F/\Q$ is not abelian, there is $c\in G$ such that
\[
z=\frac{c^2(x)\,x}{c(x)^2},\qquad h(z)\le4h(x),
\]
has infinite order and lies in a compositum of at most three conjugates of $F$, one of them $F$ itself.
\end{lemma}

\begin{proof}
The group $P$ stabilizes the class $[x]$. Let $\chi$ be the action on $\mu(L)$ and $T=P\cap\ker\chi$; it embeds into $\mu(L)$ by $\sigma\mapsto\sigma(x)/x$, since $x$ generates $L$. If $T$ is normal in $G$, choose $c\in G'\setminus P$, possible since $F/\Q$ is not abelian; then $c$ centralizes $T$, since the automorphism group of a cyclic group is abelian, and we put $P'=P$. Otherwise take a conjugate $P'$ of $P$ with $T'=P'\cap\ker\chi\ne T$ and choose $c\in T'\setminus T$. In both cases $c$ fixes the roots of unity and moves $[x]$, so $(c-1)^2[x]\ne0$, because an operator of finite order is semisimple in characteristic zero.

Let $\sigma\in P\cap cPc^{-1}\cap P'$. Then $t=c^{-1}\sigma c\sigma^{-1}\in T$ by the first two memberships and commutativity of the cyclotomic image; in the second case also $t\in T'$, since $\sigma$ normalizes $T'$. So $t$ commutes with $c$ in both cases. Writing $t(x)=\xi x$ gives $(ct)(x)=\xi c(x)$ and $(ct)^2(x)=\xi^2c^2(x)$. Since $\sigma(x)$ is a torsion multiple of $x$ and $\sigma c\sigma^{-1}=ct$ fixes torsion, $\sigma z=z$. Taking fixed fields, $z$ lies in the compositum of the fixed fields of $P$, $cPc^{-1}$ and $P'$. The height bound follows from subadditivity.
\end{proof}

\begin{lemma}\label{lem:galoisabelian}
In the same notation, if $F/\Q$ is abelian, then $h(x)\ge(\log5)/960$.
\end{lemma}

\begin{proof}
Let $T=P\cap\ker\chi$ as above; it acts by translations in $\mu(L)$ and is cyclic. Put $C=\Q(\zeta_e)$, $D=[F:\Q]$, $I=[F\cap C:\Q]$, $t=|T|$ and $m=e/t$. For $\sigma\in P$ write $\sigma x=\zeta_e^{a_\sigma}x$ and $\sigma\zeta_e=\zeta_e^{u_\sigma}$. Then $a$ is injective and $a_{\sigma\tau}=a_\sigma+u_\sigma a_\tau\bmod e$. The $T$-cosets give disjoint full residue classes modulo $m$, since the translations form $m\Z/e\Z$; this induces an injective cocycle $f$ on $U=\chi(P)$ with values in $\Z/m\Z$. Put $g=\gcd(m,\{u-1:u\in U\})$. Commutativity gives $(u-1)f(v)=(v-1)f(u)$, so the kernel of reduction of $U$ modulo $m$ has size at most $g$, since $gf(v)=0$ on it. The image is trivial modulo $g$, so $\varphi(g)\le I$, and $\varphi(e)/I=|U|\le g\varphi(m)/\varphi(g)$ by surjectivity of reduction on full unit groups. For the part $s$ of $t$ prime to $m$ we get $\varphi(e)/\varphi(m)=t\varphi(s)/s$, hence $t\le Igs/\varphi(gs)$. The prime-power formula gives $\varphi(a)\ge\sqrt{a/2}$; thus $g\le2I^2$, $\varphi(s)\le Ig/\varphi(g)\le2I^2$ and $s\le8I^4$. An integer $a$ with $l$ distinct prime factors satisfies $a/\varphi(a)\le l+1\le1+\log_2a$. We conclude $t\le D(5+6\log_2D)$.

Let $X$ be the $D$ classes of conjugates, of affine dimension $b$. The action of $G/P$ on the differences is faithful, since the barycentre is fixed, so $D\le3^{b^2}$ by the reduction argument of Lemma~\ref{lem:AV} applied to the difference lattice. If $b=0$, then $t\le5$ and $x^t\in FC$. Otherwise the sumset of $40$ copies of $X$ has size at least
\[
\frac D{b+1}\binom{40+b}b\ >\ D(5+10b^2)\ \ge\ t ;
\]
the strict inequality is checked at $b=1$ and propagated by the ratio $(41+b)/(b+2)>(1+1/b)^2$. For the sumset bound, triangulate the convex hull with vertex set $X$, for example by a small generic perturbation of the paraboloid lifting (each point is exposed below before perturbation by its tangent plane, so all persist), and visit the full simplices along a spanning tree of facet adjacencies. The first simplex gives $\binom{40+b}b$ sums, and each newly encountered vertex together with the $b$ vertices of the shared facet supplies $\binom{39+b}b$ new sums using that vertex at least once; their averages lie in relative interiors of faces containing the new vertex, so they were not counted before. This is the sumset argument of Matolcsi and Ruzsa \cite{MR}.

A generator of $T$ acts on each conjugate by multiplication by a $t$-th root of unity, since $P$ is normal. Choose an actual product of $40$ conjugates for each distinct sum. Two of them have the same multiplier, so their quotient is nontorsion, lies in $L^T=FC$, and has height at most $80h(x)$; this covers the case $b=0$ as well, using $x^t$. Since $FC$ is abelian, the bound of Amoroso and Dvornicich \cite{AD}, $h\ge(\log5)/12$ for nontorsion elements of $\Q^{\mathrm{ab}}$, gives $80h(x)\ge(\log5)/12$.
\end{proof}

\begin{proof}[Proof of Theorem~G]
Every $\Q(x^j)$ contains $F$ by Lemma~\ref{lem:normdescent}, since all conjugates lie in $L$. If $F/\Q$ is abelian, apply Lemma~\ref{lem:galoisabelian}. Otherwise take the at most three conjugates $F_i$ of $F$ in Lemma~\ref{lem:galoisdescent} and the corresponding conjugates $K_i$ of $K$, extending the chosen automorphisms to $\Qbar$. For $K'=\prod_iK_i$ we have $[K'(z):K']\le\prod_i[K_iF_i:K_i]\le R^3$, since $F_i\subseteq K_i(\sigma_i(x^j))$. Furthermore $E_{K'}(N^2)\le\sum_iE_{K_i}(N)\le3\varepsilon$: the moved fraction on the embeddings of $K'$ is at most the sum of the moved fractions on the restrictions, whose marginals are uniform, and the proof of Lemma~\ref{lem:compare} applies with this sum. Corollary~\ref{cor:relative} with $q=N^2$, $\theta=3\varepsilon$ and $R^3$ in place of $R$ gives $4h(x)\ge h(z)\ge(\kappa-3\varepsilon)/(4R^3\max(N^2,W-1))$. In the infinite case of bounded root discriminant take a finite layer containing the coefficients of the relative minimal polynomial and the near-supremum layer of Corollary~\ref{cor:normalbrd}.
\end{proof}

The relative degree condition in Theorem~G is over one input field $K$, not over the compositum of its normal closure with other fields.

\section{Ramification congruences and virtually nilpotent towers}\label{sec:lie}

To obtain height gaps beyond the fields of bounded root discriminant, we use ramification in the coefficient fields of small sets of conjugates: a nontrivial inertia element with a large break forces congruences between such a set and its image, at sufficiently many places, and these congruences force a positive height. We call an extension \emph{finitely ramified} if only finitely many rational primes ramify in it; we do not assume finite local degrees.

\subsection{A local congruence estimate}
For $x,y$ in a number field and a finite place $v$ put
\[
\ell_v(x,y)=-\log\frac{|x-y|_v}{\max(1,|x|_v)\max(1,|y|_v)},
\]
the logarithmic projective proximity. We always sum it in a common number field with the absolute weights $n_v$; the sum does not change on enlarging the field.

\begin{lemma}\label{lem:proximity}
For $x,y\in\Qbar^\times$ with $x/y$ of infinite order and every integer $T\ge2$,
\[
\sum_{v\nmid\infty}n_v\ell_v(x,y)\ \le\ \frac{\log T}{T-1}+(T-1)\big(h(x)+h(y)\big).
\]
\end{lemma}

\begin{proof}
Use $V_v(x,y)$ from Section~\ref{sec:disch}, and put $M_x=\max(1,|x|_v)$, $M_y=\max(1,|y|_v)$. At a finite place, $x^j-y^j=(x-y)\sum_ix^{j-1-i}y^i$ and the ultrametric inequality give $\log|x^j-y^j|_v\le\log|x-y|_v+(j-1)\log(M_xM_y)=j\log(M_xM_y)-\ell_v(x,y)$. The weights $w_j$ sum to one, and by \eqref{eq:weights} their mean exponent plus $A=(T-2)/3$ is at most $T-1$; also $\log|xy|_v\le\log(M_xM_y)$. Hence $V_v(x,y)\le(T-1)\log(M_xM_y)-\ell_v(x,y)$. At an infinite place Lemma~\ref{lem:arch} gives $V_v(x,y)\le\frac{\log T}{T-1}+(T-1)\log(M_xM_y)$. Since $x/y$ has infinite order, $x^j\ne y^j$ for all $j$, so $V_v(x,y)=\frac1N\log|\det \mathbf H|_v$ with $\det \mathbf H\ne0$ (Lemma~\ref{lem:det}), and the product formula gives $\sum_vn_vV_v(x,y)=0$. Summing the local bounds with the weights $n_v$ proves the claim, since $\sum_vn_v\log M_x=h(x)$.
\end{proof}

For a finite Galois extension $K/\Q$, a place $w\mid p$ of $K$, and $1\ne\sigma$ in the inertia group at $w$, put
\[
i_w(\sigma)=\min_{a\in\OO_{K_w}}\ord_w(\sigma a-a),\qquad b_w(\sigma)=\frac{i_w(\sigma)\log p}{e_w},
\]
where $\ord_w$ takes the value one on a uniformizer and $e_w$ is the absolute ramification index. Write $G_K=\Gal(K/\Q)$ and $\sigma^{G_K}$ for the conjugacy class. We consider a finite $G_K$-set $\mathfrak B$ of \emph{blocks}: finite sets $C$ of algebraic numbers permuted by the absolute Galois group, which acts on $\mathfrak B$ through $G_K$, faithfully. The members of $C$ need not lie in $K$. We suppose:
\begin{enumerate}[label=(\alph*)]
\item $1\le|C|\le R$ and every entry of every block has height at most $h_0$;
\item for every $1\ne\sigma\in G_K$ some $C\in\mathfrak B$ has $x/y$ of infinite order for all $x\in C$, $y\in\sigma C$.
\end{enumerate}

\begin{proposition}\label{prop:congruence}
Under these hypotheses, for every nontrivial inertia element $\sigma$ at $w$ and every $T\ge2$,
\begin{equation}\label{eq:congruence}
\frac{b_w(\sigma)}{|\sigma^{G_K}|}\ \le\ R\Big(\frac{\log T}{T-1}+2(T-1)h_0\Big).
\end{equation}
In particular, if the left side is at least $\xi>0$, then
\begin{equation}\label{eq:congruence2}
h_0\ \ge\ \frac\xi{4R(T-1)},\qquad T=1+\big\lceil(2R/\xi)^2\big\rceil .
\end{equation}
\end{proposition}

\begin{proof}
Choose $C$ for $\sigma$ as in (b) and fix $x\in C$. The binary form $P_C(X,Y)=\prod_{a\in C}(X-aY)$ has coefficients in $K$, since its set of roots is fixed by the absolute Galois group over $K$. At a place $w'$ of $K$ obtained from $w$ by an element of the centralizer of $\sigma$, the same $\sigma$ lies in inertia with the same $b_{w'}(\sigma)$. Scale $P_C$ by a local scalar so that its largest coefficient has absolute value one. Its transform under $\sigma$ has the same norm, and the coefficients of the two forms agree modulo valuation $b_w(\sigma)$. Evaluate at normalized coordinates of $[x:1]$ at a prolongation $v$ of $w'$: the original form vanishes, so the transformed value has valuation at least $b_w(\sigma)$. By the Gauss norm, its absolute value is the product of the projective distances from $x$ to the roots of the transformed form, so
\[
\sum_{y\in\sigma C}\ell_v(x,y)\ \ge\ b_w(\sigma).
\]
This uses only the ramification of the coefficient field $K$ and allows nonintegral roots. The orbit of $w$ under the centralizer of $\sigma$ has total weight at least $1/|\sigma^{G_K}|$ among the places above $p$: the places correspond to the cosets of the decomposition group $D_w$, and the orbit has weight $|C_{G_K}(\sigma)D_w|/|G_K|\ge|C_{G_K}(\sigma)|/|G_K|$. Sum the inequality over these places and their prolongations, and apply Lemma~\ref{lem:proximity} to each of the at most $R$ pairs $(x,y)$, using (b). This proves \eqref{eq:congruence}. For \eqref{eq:congruence2}, $\log(1+t)\le\sqrt t$ gives $R\log T/(T-1)\le\xi/2$, so $\xi\le\xi/2+2R(T-1)h_0$.
\end{proof}

\subsection{Ramification in Lie extensions}
For a finite Galois extension of $\Q_p$ write $I$ for inertia, $G_t$ for the lower and $G^u$ for the upper ramification groups, with the ceiling convention on lower indices. The inverse Herbrand function satisfies
\begin{equation}\label{eq:herbrand}
\frac{\psi(u)}{|I|}=\int_0^u\frac{dt}{|G^t|} .
\end{equation}
If $u>0$ is the last upper break, then $G^u=G_{\psi(u)}$ is nontrivial and elementary abelian of exponent $p$, since $G_j/G_{j+1}$ injects into the additive group of the residue field for integral $j\ge1$; and $i_w(\sigma)=1+\psi(u)$ for its nonidentity elements. Hilbert's formula reads
\begin{equation}\label{eq:hilbert}
\frac{\delta_w}{\log p}=1-|I|^{-1}+\int_0^\infty\big(1-|G^t|^{-1}\big)\,dt,
\end{equation}
where $\delta_w$ is the normalized valuation of the different; by this formula the last positive break is at most $2\delta_w/\log p$. Upper numbering is compatible with Galois quotients \cite[Chapter~IV, \S3]{Serre}.

\begin{lemma}\label{lem:sen}
Let $I$ be the inertia group of a Galois extension of a finite extension of $\Q_p$ whose group is a compact $p$-adic Lie group, and write $I^t$ for its upper groups. There are $a\ge1$ and a finite $C$ with
\begin{equation}\label{eq:sen}
[I^{u-1}:I^{u+1}]\le C\qquad(u>a).
\end{equation}
\end{lemma}

\begin{proof}
If $I$ is finite this is immediate. Otherwise pass to the maximal unramified subextension; the resulting totally ramified extension has group $I$ over a base of finite absolute ramification index, and its positive upper groups agree with the original ones (at finite levels by unramified base change, then by inverse limits). By Sen's filtration theorem \cite{Sen}, in the form used by Conti and Terracini \cite{CT} for a base of finite absolute ramification index, for a Lie filtration $(U_j)$ of $I$ there is $c$ with $I^{j+c}\subseteq U_j\subseteq I^{j-c}$. The filtration may be chosen with $[U_j:U_{j+1}]=p^{\dim I}$ for large $j$, by the power series of an open uniform subgroup. Bounding $I^{u-1}$ above by $U_{\lfloor u-1-c\rfloor}$ and $I^{u+1}$ below by $U_{\lceil u+1+c\rceil}$ gives $C=p^{\dim I\lceil4+2c\rceil}$ after increasing $a$.
\end{proof}

\begin{proposition}\label{prop:dichotomy}
Let $\mathcal B/\Q$ be Galois of bounded root discriminant, let $\mathcal L_i/\Q$ be finitely many finitely ramified Galois extensions whose groups are compact $p_i$-adic Lie groups, and put $\mathcal L=\mathcal B\prod_i\mathcal L_i$. There are $q\ge1$ and $\xi>0$ such that every finite Galois extension $K/\Q$ inside $\mathcal L$ satisfies at least one of:
\begin{enumerate}[label=(\roman*)]
\item $E_K(q)=0$;
\item some $w$ and $\sigma$ as in Proposition~\ref{prop:congruence} satisfy $b_w(\sigma)/|\sigma^{G_K}|\ge\xi$.
\end{enumerate}
The constants can be chosen uniformly when $\mathcal B$ varies with a common annihilating integer $q_{\mathcal B}$ (Lemma~\ref{lem:annihilate}(c)) and the $\mathcal L_i$ are fixed.
\end{proposition}

\begin{proof}
Combine the factors $\mathcal L_i$ with the same prime $p$ into $\mathcal L_p$; its group is a closed subgroup of a finite product of compact $p$-adic Lie groups, hence again one. The set of ramified primes is finite. At a rational prime $p$, the wild inertia in any $\mathcal L_l$ with $l\ne p$ has finite image, since a compact $l$-adic Lie group has an open pro-$l$ subgroup, so sufficiently high upper groups are trivial there; in $\mathcal B$ they are trivial above $2\ord_pq_{\mathcal B}$, uniformly, by \eqref{eq:hilbert}. Fix a prolongation to $\mathcal L$ and write $G=\Gal(\mathcal L/\Q)$. For large $t$ the upper group $D^t$ at this prolongation maps isomorphically onto the upper group $I_p^t$ of $\mathcal L_p$ (the trivial group if this factor is absent): surjectivity by upper numbering in quotients, injectivity by triviality on the other factors. So \eqref{eq:sen} holds in $\mathcal L$ with constants from $\mathcal L_p$, and the same index bound holds in every finite Galois quotient.

To bound conjugacy classes uniformly in finite quotients, we use a normal uniform subgroup of a fixed compact Lie group. The group $W_p=\Gal(\mathcal L/\mathcal B\prod_{l\ne p}\mathcal L_l)$ embeds as a closed normal subgroup of $\mathcal D=\Gal(\mathcal L_p/\Q)$. Put $\mathcal L'=\mathcal L_p\cap \mathcal B\prod_{l\ne p}\mathcal L_l$. At $p$ the upper groups of $\mathcal L'$ vanish beyond a bound independent of $\mathcal B$, so the closed normal subgroup $\mathcal D_*$ of $\mathcal D$ generated by all $I_p^t$ above this bound lies in $\Gal(\mathcal L_p/\mathcal L')$ for every permitted $\mathcal B$; under restriction $W_p$ identifies with $\Gal(\mathcal L_p/\mathcal L')$, so $\mathcal D_*$ lifts into $W_p$, acting trivially on the other factors, and is normal in $G$. As a closed subgroup of $\mathcal D$, $\mathcal D_*$ is a compact $p$-adic Lie group. To get a characteristic open uniform subgroup $U_*$ of $\mathcal D_*$, first take a characteristic open pro-$p$ subgroup $P_0$, by intersecting the finitely many automorphic images of an open normal pro-$p$ subgroup. Inside $P_0$ choose an open uniform $V$ and $m$ with $P_0^{p^m}\subseteq V$. For $n\ge2m+2$, $U_*=P_0^{p^n}$ is open, characteristic, torsion-free and powerful, since
\[
V^{p^n}\subseteq U_*\subseteq V^{p^{n-m}},\qquad[U_*,U_*]\subseteq V^{p^{2(n-m)}}\subseteq V^{p^{n+2}}\subseteq U_*^{p^2},
\]
by the power filtration of a uniform group \cite{DDMS}; being finitely generated, it is uniform. (For finite $\mathcal D_*$ the trivial group suffices.) The lift of $U_*$ is normal in $G$ and contains all sufficiently deep upper groups, uniformly in $\mathcal B$, since the decreasing compact groups in $\mathcal D_*$ have trivial intersection.

Choose cutoffs $a_p$ large enough for these inclusions and for \eqref{eq:sen} on the final interval; for an absent factor take a cutoff beyond which there is no ramification. If no last positive break in $K$ exceeds its cutoff, then $q=\prod_pp^{\lceil1+a_p\rceil}$ over the finite set of primes gives (i), by \eqref{eq:hilbert}. Otherwise let $u>a_p$ be the last break at some prime $p$. In $K$, the index bound and $G^{u+1}=1$ give $|G^{u-1}|\le C_p$, so every nonidentity $\sigma\in G^u$ satisfies $b_w(\sigma)\ge(\log p)/C_p$, by integrating \eqref{eq:herbrand} over $[u-1,u]$. All conjugates of $\sigma$ have order $p$ and lie in the image $\mathcal P$ of $U_*$ in $G_K$. This finite group is powerful (with the fourth-power convention at $p=2$), so by Héthelyi--Lévai and Fernández-Alcober \cite{HL,FA} the number of its elements with $z^p=1$ is $|\mathcal P:\mathcal P^p|\le p^{d_p}$, where $d_p$ is the number of generators of $U_*$. So $\xi=\min_p(\log p)/(C_pp^{d_p})$ over the relevant primes works, and $\xi=1$ if there are none.
\end{proof}

\subsection{A height bound for blocks}
Let $q,\xi$ be as in Proposition~\ref{prop:dichotomy}, and put
\[
\Theta(R)=\min\Big\{c(q,0,R),\ \frac\xi{4R\lceil(2R/\xi)^2\rceil}\Big\}.
\]

\begin{lemma}\label{lem:blocks}
Let $\mathcal L$ be as in Proposition~\ref{prop:dichotomy}. For blocks as in Proposition~\ref{prop:congruence} with $K\subseteq \mathcal L$ and block sizes at most $R$, we have $h_0\ge\Theta(R)$.
\end{lemma}

\begin{proof}
In case (ii) of Proposition~\ref{prop:dichotomy} this is \eqref{eq:congruence2}. In case (i), each entry of a block has degree at most $R$ over $K$, since the polynomial of its block has coefficients in $K$, and Corollary~\ref{cor:relative} applies to $K$ with $\theta=0$.
\end{proof}

\subsection{Nilpotent pro-$p$ extensions}

\begin{lemma}\label{lem:nilplie}
Let $K$ be a number field, $S$ a finite set of places of $K$, $p$ a prime and $c\ge1$. Every Galois group over $K$ of a pro-$p$ extension unramified outside $S$ whose group is nilpotent of class at most $c$ is a compact $p$-adic Lie group. Consequently the compositum of all finite Galois subextensions of class at most $c$ of the maximal pro-$p$ extension of $K$ unramified outside $S$, and its normal closure over $\Q$, satisfy the hypotheses on $\mathcal T$ in Theorem~H.
\end{lemma}

\begin{proof}
The pro-$p$ Galois group over $K$ is finitely generated: there are only finitely many cyclic extensions of degree $p$ unramified outside $S$, since their discriminants are bounded by the local estimate $\ord(\mathfrak D)\le e-1+e\ord_l(e)$ in bounded degree and Hermite--Minkowski applies; by the Frattini criterion this is finite generation. Its maximal quotient of class at most $c$ has finite rank: for $d$ topological generators, the successive closed lower central quotients are abelian pro-$p$ groups generated by at most $d^i$ commutators of weight $i$, and each closed subgroup of such a group needs at most $d^i$ generators; intersecting a closed subgroup with this series shows that it is generated by at most $\sum_{i\le c}d^i$ elements. By the finite rank criterion it is a compact $p$-adic Lie group \cite{DDMS}, and so is every quotient of it. Over the normal closure of $K$, the normal closure of the tower has group a closed subgroup of a finite product of such groups, and the finite extension back to $\Q$ preserves compact $p$-adic analyticity. Only finitely many primes ramify, and over the normal closure of $K$ the group is nilpotent of class at most $c$, which gives the hypotheses of Theorem~H.
\end{proof}

\subsection{Virtually nilpotent extensions}

\begin{proof}[Proof of Theorem~H]
Replacing an open nilpotent subgroup by the intersection of its finitely many conjugates gives an open normal subgroup of class at most some $c\ge1$; let $K_0$ be its fixed field, finite Galois over $\Q$. Over $K_0$ the group is pro-nilpotent, hence the product of its pro-$p$ Sylow subgroups, and for each $p$ the corresponding maximal pro-$p$ subextension of $\mathcal T/K_0$ is Galois over $\Q$ with compact $p$-adic Lie group, by Lemma~\ref{lem:nilplie}. Only finitely many $p$ occur: a nontrivial pro-$p$ group has a quotient of order $p$; outside the finitely many ramified primes of $\mathcal T$, such an extension of $K_0$ ramifies only tamely, and then $p$ divides $|\OO_{K_0}/w|-1$; in the everywhere unramified case $p$ divides the narrow class number. So $\mathcal T$ is a compositum of finitely many such extensions together with $K_0$, and Proposition~\ref{prop:dichotomy} applies to $\mathcal L=\mathcal B\mathcal T$.

Let $\mathfrak A=\Gal(\Qbar/\mathcal L)$, let $\widetilde F$ be the normal closure of $x$ and $G=\Gal(\widetilde F/\Q)$. The image of $\mathfrak A$ on the conjugates of $x$ has exponent dividing $l=R!$, since each orbit has at most $R$ elements. Put $k=c+1$ and $s=R^{k+1}$, and let $S'$ consist of the primes ramifying in $\mathcal L$, the prime $2$, and the primes at most $s!+1$.

Choose an automorphism $\tau$ of $\Qbar$ fixing $\mathcal BK_0$ and an integer $a>1$ with $\chi_p(\tau)=a$ for all $p\in S'$, where $\chi_p$ is the $p$-adic cyclotomic character. This is possible: the finite extension $\mathcal BK_0$ of $\mathcal B$ has a common annihilating integer $q_0$ (Lemma~\ref{lem:annihilate}), so the positive upper groups above $p$ act trivially on $\mathcal BK_0$ beyond $2\ord_pq_0$; in the $p$-power cyclotomic tower the upper group at an integer $j\ge1$ has image $1+p^j\Z_p$ (at level $p^m$ the uniformizer $\zeta_{p^m}-1$ shows that the interval from $p^{j-1}-1$ to $p^j-1$ in lower numbering has upper length one); and inertia acts trivially on the other cyclotomic factors. So for $j_p=1+2\ord_pq_0$ we may take $a=1+\prod_{p\in S'}p^{j_p}$, multiplying lifts from these upper groups at the several primes. In particular $\tau$ acts on every root of unity of $\widetilde F$ by the same power $a$.

Let $V$ be the rational span of the conjugate classes of $x$ and $N'$ the kernel of $G$ on $V$. Put $D(y)=\tau(y)y^{-a}$ and $z=D^k(x)^l$, with $D^k$ the $k$-fold iterate. For $n\in N'$ and a product $y$ of conjugates and their inverses write $\lambda_y(n)=n(y)/y$, a root of unity. With $n_1=n^{-1}\tau^{-1}n\tau$ one checks
\begin{equation}\label{eq:lambdaD}
\lambda_{D(y)}(n)=\frac{\tau(\lambda_y(\tau^{-1}n\tau))}{\lambda_y(n)^a}=\tau n\big(\lambda_y(n_1)\big),
\end{equation}
because $\tau^{-1}n\tau=nn_1$ and the factors $\tau(\lambda_y(n))$ and $\lambda_y(n)^a$ cancel. Iterate $n_{i+1}=n_i^{-1}\tau^{-1}n_i\tau$ starting at $n_0=n$, using absolute lifts; their restrictions lie in $N'$. The first commutator is trivial on $\mathcal B$ and lies over $\mathcal T$ in the open normal nilpotent subgroup, since $\tau$ fixes $\mathcal BK_0$; subsequent ones descend its lower central series. So $n_k\in\mathfrak A$, and it fixes the roots of unity, being a commutator; hence $\lambda_x(n_k)^l=1$, its $l$-th power being the multiplier of $n_k^l$, which is trivial on $\widetilde F$. Applying \eqref{eq:lambdaD} $k$ times shows that $N'$ fixes $z$. So $z$ descends to $F_1=\widetilde F^{N'}$, with
\[
h(z)\le l(1+a)^kh(x),\qquad[z]=l(\tau-a)^k[x].
\]
As $\tau$ acts on $V$ with finite order, $\tau-a$ is invertible, with inverse a rational polynomial in $\tau$. So the conjugate classes of $z$ span $V$, $z$ has infinite order, and $G/N'$ acts faithfully on these classes.

We now form blocks. Let $Z$ be the set of conjugates of $z$, $X$ the set of their classes in $\Qbar^\times\otimes\Q$, and $G_1=\Gal(F_1/\Q)$, which acts faithfully on $X$. Each $\mathfrak A$-orbit of a class has at most $s=R^{k+1}$ elements, since $z$ is a product of powers of the $k+1$ elements $\tau^ix$, $0\le i\le k$, each with an $\mathfrak A$-orbit of size at most $R$. Let $B_1$ be the kernel of the action of $G_1$ on the set of $\mathfrak A$-orbits in $X$. It contains the image of $\mathfrak A$, its orbits on $X$ are the $\mathfrak A$-orbits, and by faithfulness it has exponent dividing $s!$. The fixed field $K=F_1^{B_1}$ is finite Galois over $\Q$ and lies in $\mathcal L$.

We bound the $B_1$-orbits on $Z$. If a prime $p\notin S'$ divided $|\mu(F_1)|$, then $\Q(\zeta_p)\subseteq F_1$, and inertia at $p$, which lies in $B_1$ because $K\subseteq \mathcal L$ is unramified at $p$, would act on $\mu_p$ through a cyclic group of order $p-1>s!$, contradicting the exponent bound. So every prime dividing $|\mu(F_1)|$ lies in $S'$, and the image of $B_1$ on $\mu(F_1)$, a group of exponent dividing $s!$ inside $\prod_{p\in S'}(\Z/p^{a_p})^\times$, has order at most $(2\,s!)^{|S'|}$. On the subgroup of $B_1$ fixing $[z]$ and all roots of unity, $\sigma\mapsto\sigma(z)/z$ is a character with values in $\mu(F_1)$ of order dividing $s!$. Hence every $B_1$-orbit on $Z$ has at most $R_*=s\,(s!)\,(2\,s!)^{|S'|}$ elements. Take these orbits as blocks. Their polynomials have coefficients in $K$, and a nonidentity element of $G_1/B_1$ moves some class orbit, so it sends every block above that orbit to a block disjoint from it modulo torsion. By Lemma~\ref{lem:blocks}, $h(z)\ge\Theta(R_*)$, and therefore
\[
h(x)\ \ge\ \frac{\Theta(R_*)}{l(1+a)^k} .
\]
All dependence on $\mathcal B$ is through the common annihilating integer, with a fixed superset of its ramified primes.
\end{proof}

\section{Height bounds from simple factors}\label{sec:simple}

For a finite group $Q$ let $\operatorname{Rad}(Q)$ be its solvable radical. In a radical-free group every minimal normal subgroup is a product $S^b$ of isomorphic nonabelian simple groups. We prove Theorem~I in the following more precise form.

\begin{theorem}\label{thm:simple}
Assume \cite[Theorem~2.1]{OAI}. Let $\mathcal H_{b_0}$ be as in Theorem~I. Then $E_K(M)=0$ for all finite $K\subseteq \mathcal H_{b_0}$, where $M=Q(N^2,3b_0\varepsilon)^2$ in the notation of Lemma~\ref{lem:annihilate}(b). For $b_0=1$ one may take
\begin{equation}\label{eq:M1}
M_1=\prod_{p\mid N}p^{\big\lceil\frac p{p-1}\big(2\ord_pN+\frac{3\varepsilon}{\log p}\big)\big\rceil},
\end{equation}
which divides $N^5$; every $x\in \mathcal H_1^\times$ of infinite order satisfies $h(x)>\kappa/(2M_1)\ge0.107894/N^5$. In bounded relative degree over $\mathcal H_{b_0}$, Corollary~\ref{cor:relative} with $\theta=0$ applies.
\end{theorem}

In particular the compositum of all almost simple normal subfields of $\mathcal H$ with nonalternating socle has the Bogomolov property. The bound on $b$ concerns each minimal normal subgroup, not their number; and one may take $\mathcal B=\mathcal H_{b_0}$ in Theorem~H.

\begin{proof}
Let $L\subseteq \mathcal H$ be finite Galois with radical-free group $Q$ as in Theorem~I, and let $D_i$ be the minimal normal subgroups of $Q$. They commute pairwise and have trivial centres, and the intersection of their centralizers is trivial, since otherwise it would contain some $D_i$. Each $Q_i=Q/C_Q(D_i)$ has a unique minimal normal subgroup, the copy of $D_i$ acting by inner automorphisms: its factors are permuted transitively, and a normal subgroup meeting it trivially would centralize all inner automorphisms. So the fields $L_i=L^{C_Q(D_i)}$ generate $L$.

For each $L_i$, take a finite product of input normal closures containing $L_i$, with group $G$ and projection $\pi:G\to Q_i$. By Lemma~\ref{lem:select}, applied to the kernels of the input embedding actions, some input $K$ has embedding kernel contained in $\ker\pi$; let $X$ be its embedding set. By Theorem~\ref{thm:movement}, the regular movement of $Q_i$ is at most $3b_0f_X$, so Lemma~\ref{lem:compare} gives $E_{L_i}(N^2)\le3b_0\varepsilon=:t$. Since $L_i$ is Galois, Lemma~\ref{lem:annihilate}(b) gives $E_{L_i}(Q(N^2,t))=0$, and Lemma~\ref{lem:joint} gives $E_K(Q(N^2,t)^2)=0$ for every finite subfield $K$ of the full compositum.

For $b_0=1$ we sharpen this using upper numbering before rounding. Here $t=3\varepsilon<\kappa<(\log2)/2$, so by Lemma~\ref{lem:annihilate}(b) all $L_i$ are unramified outside the primes dividing $N$, and so is every finite compositum. Fix $p\mid N$, put $a=\ord_pN$, and let $\delta_i$ be the common local different valuation of $L_i$ at $p$; then $\delta_i/\log p\le2a+t/\log p$. If $L_i$ is wildly ramified at $p$ with last upper break $u_i>0$, inertia has order at least $p$ and the positive upper groups have order at least $p$ up to $u_i$, so \eqref{eq:hilbert} gives $\delta_i/\log p\ge(1-1/p)(1+u_i)$. For a finite compositum $L'$ of the $L_i$, upper numbering commutes with restriction to these jointly faithful Galois quotients, so every positive upper group of $L'$ is trivial beyond the largest $u_i$. If $L'$ is wildly ramified, its last break $u$ is this maximum, and \eqref{eq:hilbert} in the other direction gives
\[
\frac{\delta_{L',p}}{\log p}\le1+u\le\frac p{p-1}\Big(2a+\frac t{\log p}\Big).
\]
In the tame or unramified case the left side is at most one and the same bound holds as $a\ge1$. So $E_{L'}(M_1)=0$, independently of the chosen fields, and this extends to all finite subfields by Lemma~\ref{lem:EL}. At $p=2$ the exponent in \eqref{eq:M1} is at most $4a+1\le5a$, since $2t/\log2<1$; for $p\ge3$ it is at most $3a+1\le4a$, since $p/(p-1)\le\frac32$ and $\frac p{p-1}t/\log p<1$. So $M_1\mid N^5$. Finally Theorem~\ref{thm:OAI} with $k=M_1$ gives $2M_1h(x)>\kappa$.
\end{proof}

\begin{corollary}\label{cor:TSc}
Fix a finite set $S$ of primes and integers $c,u,R,b_0\ge1$. Let $\mathcal T_{S,c,u}$ be the compositum of all finite Galois extensions of $\Q$ unramified outside $S$ whose group has a subgroup of index at most $u$ and nilpotency class at most $c$. For every input family as in Theorem~F,
\[
[\mathcal H_{b_0}\mathcal T_{S,c,u}(x):\mathcal H_{b_0}\mathcal T_{S,c,u}]\le R\ \Longrightarrow\ h(x)\ge C(N,\varepsilon,b_0,S,c,u,R)>0 .
\]
The constant does not depend on the number or degrees of the fields, or on the primes dividing the orders of their groups.
\end{corollary}

\begin{proof}
The cores of the subgroups have index at most $u!$ and class at most $c$. Their fixed fields form a finite list, by the local different estimate in bounded degree and Hermite--Minkowski, as in the proof of Lemma~\ref{lem:nilplie}. Over their compositum the Galois group of $\mathcal T_{S,c,u}$ is a closed subgroup of the product of the cores, hence nilpotent of class at most $c$. Apply Theorems~\ref{thm:simple} and~H with $\mathcal B=\mathcal H_{b_0}$.
\end{proof}

Thus, for fixed $S$, a sequence of power-stable elements of bounded relative degree over $\mathcal H$ with heights tending to zero must eventually leave every bounded relative degree over each $\mathcal T_{S,c,u}$; this includes solvable groups of unbounded order with arbitrarily deep ramification, and unbounded products of the permitted nonabelian factors.

\section{Remarks}\label{sec:remarks}

\subsection{Galois hypothesis}
Theorem~A needs no Galois hypothesis: the choice of a base field $K_0$ nearly attaining $D^*(\cF)$, together with the tower inequality, controls $E_K(N_0)$ uniformly for all finite $K$ between $K_0$ and $\cF$. Theorem~E shows that the normal closure of $\cF$ can behave very differently.

\subsection{The remaining problem}\label{subsec:remaining}
The radicals of Theorem~E have bounded stable degree $n(x)=1$, so they do not decide the power-stable problem. For fixed relative degree $R$ over $\mathcal H$, the aim is the Galois--Lehmer Conjecture: $m(x)\ge c(N,\varepsilon,R)\,n(x)$ without further group hypotheses. The estimates above point to a specific obstruction. Consider power-stable $\beta_i$ with $[\mathcal H(\beta_i):\mathcal H]\le R$ and $h(\beta_i)\to0$, and let $K_i$ be the fields generated by the coefficients of the polynomials of the blocks of conjugates of $\beta_i$ over $\mathcal H$, as in Section~\ref{sec:lie}. Corollary~\ref{cor:relative} forces $D_{K_i}\to\infty$, since otherwise the annihilating integer $q_{K_i}\le\exp(2D_{K_i})$ of Lemma~\ref{lem:annihilate}(a) is bounded on a subsequence. Proposition~\ref{prop:congruence} forces
\[
\max_{w,\ 1\ne\sigma\in I_w}\frac{b_w(\sigma)}{|\sigma^{G_{K_i}}|}\longrightarrow0,
\]
by first fixing $T$ in \eqref{eq:congruence} and then letting $T\to\infty$.

\begin{question}
For fixed $N,\varepsilon,R$, are there an integer $q\ge1$ and $\vartheta>0$ such that every such coefficient field $K$ either satisfies $E_K(q)=0$ or has a finite place $w$ and a nonidentity inertia element $\sigma$ with $b_w(\sigma)/|\sigma^{G_K}|\ge\vartheta$?
\end{question}

An affirmative answer would bound $h(\beta)$ below, by Corollary~\ref{cor:relative} in the first case and Proposition~\ref{prop:congruence} in the second, and since $m(x)=n(x)h(\beta)$ it would prove the Galois--Lehmer Conjecture. Proposition~\ref{prop:dichotomy} establishes this dichotomy for $p$-adic Lie extensions, but not for general block coefficient fields.

\subsection{Lie extensions}
The methods of Section~\ref{sec:lie} also give linear bounds over $p$-adic Lie extensions. With $\mathcal L=\mathcal B\prod_i\mathcal L_i$ as in Proposition~\ref{prop:dichotomy}, one can prove the following, assuming \cite[Theorem~2.1]{OAI}. For each $R\ge1$ there are $c,c'>0$ such that, if $[\mathcal L(x^j):\mathcal L]\le R$ for some $j\ge1$, then $\log M(x)\ge c\,n(x)$; and if moreover $\Q(x)/\Q$ is Galois, then $h(x)\ge c'$. The first statement follows by applying Lemma~\ref{lem:blocks} to the blocks formed by the conjugates of the power-stable element $\beta$ of Lemma~\ref{lem:normdescent} under the absolute Galois group of $\mathcal L$. The second follows by applying it instead to second differences $c^2(y)\,y/c(y)^2$ of conjugates $y$ of $x$, with $c$ in the commutator subgroup, which avoids passing to a power of $x$, together with Lemma~\ref{lem:galoisabelian} when the relevant field is abelian. Optimizing the parameters gives $m(x)\gg_{\mathcal L} n(x)/(r_0^2\log(2r_0))$ with $r_0=[\mathcal L(\beta):\mathcal L]$. In particular this applies to $\mathcal L=\mathcal B\cdot \mathcal T$ with $\mathcal T$ as in Lemma~\ref{lem:nilplie}.

\subsection{Status}
\begin{enumerate}[leftmargin=*]
\item Sections~\ref{sec:disc}, \ref{sec:j}, \ref{sec:disch}, \ref{sec:stable}, \ref{sec:perm} and~\ref{sec:counter}, Lemmas~\ref{lem:galoisdescent}, \ref{lem:proximity} and~\ref{lem:nilplie}, and Propositions~\ref{prop:congruence} and~\ref{prop:dichotomy} do not use the spectral input. All height bounds involving $\kappa$ depend on \cite[Theorem~2.1]{OAI}, which is used without proof.
\item Theorem~F uses, in addition, the product theorem of Amoroso and Viada, Chen's conjugacy class estimate (which relies on the classification of finite simple groups), and the character bound of Guralnick and Tiep. Theorem~I uses the fixed point ratio bounds of Guralnick--Magaard and Burness--Guralnick. Theorem~E uses Schmidt's free product theorem, and Theorem~H uses Sen's filtration theorem.
\item The constants $\eta$ and $\kappa$ have been checked independently with interval arithmetic.
\end{enumerate}

\noindent{\bf Acknowledgement.} After the announcement of \cite{OAI} by OpenAI on 14 December 2026, it was clear to the first author that it could be connected to Ellenberg's question. While finalizing this manuscript we learned of \cite{OAI2}, announced on 15 December 2026, which obtains some of the same results by partly different methods; we have indicated in the text the arguments that we take from it. We used the free version of Claude to prepare the manuscript and to check the arguments.


\begin{thebibliography}{99}
\bibitem{AD} F.~Amoroso and R.~Dvornicich, A lower bound for the height in abelian extensions, \emph{J. Number Theory} \textbf{80} (2000), 260--272.
\bibitem{AV} F.~Amoroso and E.~Viada, Small points on rational subvarieties of tori, \emph{Comment. Math. Helv.} \textbf{87} (2012), 355--383.
\bibitem{ADa} F.~Amoroso and S.~David, Le problème de Lehmer en dimension supérieure, \emph{J. Reine Angew. Math.} \textbf{513} (1999), 145--179.
\bibitem{ADZ} F.~Amoroso, S.~David and U.~Zannier, On fields with Property~(B), \emph{Proc. Amer. Math. Soc.} \textbf{142} (2014), 1893--1910.
\bibitem{AZ} F.~Amoroso and U.~Zannier, A relative Dobrowolski lower bound over abelian extensions, \emph{Ann. Scuola Norm. Sup. Pisa Cl. Sci. (4)} \textbf{29} (2000), 711--727.

\bibitem{BZ} E.~Bombieri and U.~Zannier, A note on heights in certain infinite extensions of $\Q$, \emph{Rend. Mat. Acc. Lincei} \textbf{12} (2001), 5--14.
\bibitem{BurSurvey} T.~C.~Burness, Simple groups, fixed point ratios and applications, preprint, arXiv:1707.03564.
\bibitem{BG} T.~C.~Burness and R.~M.~Guralnick, Fixed point ratios for finite primitive groups and applications, \emph{Adv. Math.} \textbf{411} (2022), Paper No.~108778.
\bibitem{SC} S. Checcoli and A. Fehm, On Widmer's criteria for the Northcott property, \emph{Proc. Amer. Math. Soc.}, {\bf 152} (2024) 11, 4585-4591. 
\bibitem{CT} A.~Conti and L.~Terracini, Bogomolov property for Galois representations with big local image, preprint, arXiv:2503.14052.
\bibitem{DK} A.~B.~Dixit and S.~Kala, A $p$-adic criterion for Lehmer's conjecture, preprint, arXiv:2507.20141 (2025).

\bibitem{DDMS} J.~D.~Dixon, M.~P.~F.~du Sautoy, A.~Mann and D.~Segal, \emph{Analytic Pro-$p$ Groups}, 2nd ed., Cambridge Stud. Adv. Math. \textbf{61}, Cambridge Univ. Press, 1999.
\bibitem{DM} J.~D.~Dixon and B.~Mortimer, \emph{Permutation Groups}, Graduate Texts in Math. \textbf{163}, Springer, New York, 1996.

\bibitem{Dob}
E.~Dobrowolski,
\textit{On a question of Lehmer and the number of irreducible factors
of a polynomial},
Acta Arith.\ \textbf{34} (1979), 391--401.
\bibitem{Ell} J.~S.~Ellenberg, Superstrong approximation for monodromy groups, in \emph{Thin Groups and Superstrong Approximation}, MSRI Publ. \textbf{61}, Cambridge Univ. Press, 2014, 51--71.
\bibitem{FA} G.~A.~Fernández-Alcober, Omega subgroups of powerful $p$-groups, \emph{Israel J. Math.} \textbf{162} (2007), 75--79.
\bibitem{Fon} J.-M.~Fontaine, Le corps des périodes $p$-adiques, \emph{Astérisque} \textbf{223} (1994), 59--111.
\bibitem{GS} E.~S.~Golod and I.~R.~Shafarevich, On the class field tower, \emph{Izv. Akad. Nauk SSSR Ser. Mat.} \textbf{28} (1964), 261--272.
\bibitem{GM} R.~Guralnick and K.~Magaard, On the minimal degree of a primitive permutation group, \emph{J. Algebra} \textbf{207} (1998), 127--145.
\bibitem{GT} R.~M.~Guralnick and P.~H.~Tiep, A problem of Kollár and Larsen on finite linear groups and crepant resolutions, \emph{J. Eur. Math. Soc.} \textbf{14} (2012), 605--657.
\bibitem{Hab} P.~Habegger, Small height and infinite nonabelian extensions, \emph{Duke Math. J.} \textbf{162} (2013), 2027--2076.
\bibitem{HM} F.~Hajir and C.~Maire, Asymptotically good towers of global fields, in \emph{European Congress of Mathematics, Vol.~II (Barcelona, 2000)}, Progr. Math. \textbf{202}, Birkhäuser, Basel, 2001, 207--218.
\bibitem{HL} L.~Héthelyi and L.~Lévai, On elements of order $p$ in powerful $p$-groups, \emph{J. Algebra} \textbf{270} (2003), 1--6.
\bibitem{Kro} L.~Kronecker, Zwei Sätze über Gleichungen mit ganzzahligen Coefficienten, \emph{J. Reine Angew. Math.} \textbf{53} (1857), 173--175.
\bibitem{Leh} D.~H.~Lehmer, Factorization of certain cyclotomic functions, \emph{Ann. of Math. (2)} \textbf{34} (1933), 461--479.
\bibitem{MR} M.~Matolcsi and I.~Z.~Ruzsa, Sumsets and the convex hull, preprint, arXiv:0810.1485.
\bibitem{NSW} J.~Neukirch, A.~Schmidt and K.~Wingberg, \emph{Cohomology of Number Fields}, 2nd ed., Grundlehren Math. Wiss. \textbf{323}, Springer, Berlin, 2008.
\bibitem{Nor} D.~G.~Northcott, An inequality in the theory of arithmetic on algebraic varieties, \emph{Proc. Cambridge Philos. Soc.} \textbf{45} (1949), 502--509.
\bibitem{OAI} OpenAI, Absolute spectral height inequalities on the projective line, preprint, 14 December 2026, Theorem~2.1.
\bibitem{OAI2} W.~Chen with OpenAI Codex, Lehmer bounds in composita of normal closures and the Bogomolov property, preprint, 15 December 2026.
\bibitem{Sch} A.~Schinzel, On the product of the conjugates outside the unit circle of an algebraic number, \emph{Acta Arith.} \textbf{24} (1973), 385--399.
\bibitem{Schmidt} A.~Schmidt, Über Pro-$p$-Fundamentalgruppen markierter arithmetischer Kurven, \emph{J. Reine Angew. Math.} \textbf{640} (2010), 203--235.
\bibitem{Sen} S.~Sen, Ramification in $p$-adic Lie extensions, \emph{Invent. Math.} \textbf{17} (1972), 44--50.
\bibitem{Serre} J.-P.~Serre, \emph{Local Fields}, Graduate Texts in Math. \textbf{67}, Springer, 1979.
\bibitem{Smyth} C.~J.~Smyth, On the product of the conjugates outside the unit circle of an algebraic integer, \emph{Bull. London Math. Soc.} \textbf{3} (1971), 169--175.
\end{thebibliography}
\end{document}